\documentclass[a4paper, oneside, svgnames]{amsart}
\usepackage{geometry}

\usepackage{amsmath}
\usepackage{amsfonts}
\usepackage{amssymb}
\usepackage{amsthm}
\usepackage{mathtools}
\usepackage{mathrsfs}
\usepackage{stmaryrd}
\usepackage{dsfont}
\usepackage[makeroom]{cancel}

\usepackage{tikz-cd}
\usepackage{graphicx}

\usepackage{caption}
\usepackage{subcaption}
\usepackage{comment}
\usepackage{enumerate}
\usepackage[disable]{todonotes}

\usepackage{url}
\usepackage{xcolor}
\usepackage[colorlinks, linkcolor=DarkBlue, citecolor=cyan, backref=page]{hyperref} 
\mathtoolsset{showonlyrefs=true}

\numberwithin{equation}{section}

\newtheorem{proposition}{Proposition}[section]
\newtheorem{lemma}[proposition]{Lemma}
\newtheorem{theorem}[proposition]{Theorem}
\newtheorem{corollary}[proposition]{Corollary}
\newtheorem{conjecture}[proposition]{Conjecture}

\theoremstyle{definition}

\newtheorem{definition}[proposition]{Definition}

\DeclareMathOperator{\DF}{DF}

\DeclareMathOperator{\Scal}{Scal}

\DeclareMathOperator{\Tr}{Tr}

\newcommand{\R}{\mathbb{R}}

\newcommand{\ddb}{i\partial \bar\partial}

\newcommand{\cB}{\mathcal{B}}

\newcommand{\cV}{\mathcal{V}}

\newcommand{\mfk}{\mathfrak{k}}

\newcommand{\autfibre}{G}
\newcommand{\cptgp}{K_{\pi,v}}
\newcommand{\cpxgp}{G_{\pi,v}}
\newcommand{\liecpt}{\mathfrak{k}_{\pi,v}}
\newcommand{\Hor}{\mathcal{H}}
\newcommand{\Ver}{\mathcal{V}}

\makeatletter
\define@key{todonotes}{AO}[]{%
    \setkeys{todonotes}{color=SkyBlue}}%
\makeatother 

\newcommand{\m}[1]{\mathcal{#1}}
\newcommand{\bb}[1]{\mathbb{#1}}
\newcommand{\mbf}[1]{\mathbf{#1}}
\newcommand{\mrm}[1]{\mathrm{#1}}
\newcommand{\mf}[1]{\mathfrak{#1}} 
\newcommand{\scr}[1]{\mathscr{#1}}

\newcommand{\dd}{\mathrm{d}}
\newcommand{\del}{\partial}
\newcommand{\delbar}{\bar\partial}

\newcommand{\ext}[1]{\bigwedge\nolimits^{#1}}
\newcommand{\osc}{optimal symplectic connection }

\newcommand{\Ok}[1]{O\left(k^{#1}\right)}
\DeclarePairedDelimiter\norm{\lVert}{\rVert}
\DeclarePairedDelimiter{\set}{\{}{\}}

\title[Wall crossing for holomorphic submersions]{Wall crossing for holomorphic submersions}

\author[Annamaria Ortu]{Annamaria Ortu}
\address{Annamaria Ortu, Department of Mathematical Sciences, University of Gothenburg and Chalmers University, 412 96 Gothenburg, Sweden}
\email{ortu@chalmers.se}

\author[Lars Martin Sektnan]{Lars Martin Sektnan}
\address{Lars Martin Sektnan, Department of Mathematical Sciences, University of Gothenburg and Chalmers University, 412 96 Gothenburg, Sweden}
\email{sektnan@chalmers.se}

\begin{document}

\begin{abstract}
We initiate the study of wall crossing phenomena for fibrations.
More precisely, we consider how the existence of certain canonical metrics on fibrations, called \emph{optimal symplectic connections}, varies with changing base polarisation, at the infinitesimal level near a given solution.
We prove that for all polarisations on the base sufficiently close to the starting one, a deformation of a holomorphic submersion admitting an optimal symplectic connection also admits one if and only if it is stable in the sense of fibrations. Moreover, the verification of fibration stability in this context is a finite-dimensional criterion.
\end{abstract}

\maketitle 
\thispagestyle{empty}

\section{Introduction}

A fundamental principle in complex geometry is that there exists a correspondence between \emph{canonical K\"ahler metrics} and \emph{stability conditions}.
Canonical metrics are usually given as solutions to geometric PDEs, partial differential equations involving the curvature of a metric. Stability conditions, on the other hand, are algebro-geometric in nature, and are defined through the positivity of certain numerical invariants.
The most notable such correspondences are the classical \emph{Hitchin--Kobayashi correspondence} and the much more recent \emph{Yau--Tian--Donaldson correspondence}. The former shows that the existence of a Hermite--Einstein metric on a vector bundle can be characterised by slope polystability, and was proved by Uhlenbeck--Yau \cite{UhlenbeckYau_HYMstability} and Donaldson \cite{Donaldson1985,donaldson87} in the '80s. The latter establishes an equivalence between the existence of K\"ahler metrics with constant scalar curvature (cscK metrics) and the algebro-geometric notion of uniform K-stability.
This correspondence, originally conjectured by Yau \cite{Yau_OpenProblems}, Tian \cite{Tian_KahlerEinstein}, and Donaldson \cite{DonaldsonToric02}, has guided over twenty years of research in K\"ahler geometry, and has recently been established by Boucksom--Jonsson \cite{BoucksomJonsson_YTD}, Darvas--Zhang \cite{DarvasZhang_YTD}, and Trusiani \cite{Trusiani_YTD} building on progress made by many, including the breakthrough of Chen--Cheng \cite{chencheng21a,chencheng21b} and Li \cite{cli23}. 

The relation between solutions to geometric PDEs and stability is inspired by Geometric Invariant Theory (GIT), which constructs a quotient when a reductive group acts on a projective variety through a notion of (poly)stability. In fact, the Kempf--Ness theorem \cite{kempfness79} characterises polystable orbits as those containing a zero of a moment map for the action. Moreover, GIT stability of a variety $X$ involves making a choice of \emph{linearisation}, that is, a lift of the action to an ample line bundle $L$ over $X$. The dependence of stability on the choice of linearisation, known as \emph{variations of GIT}, is a classical well-understood phenomenon (see the work of Thaddeus \cite{thaddeus96}), and gives rise to a \emph{wall-and-chamber} decomposition on the space of polarisations: stability is constant within a chamber, and changes when a wall is crossed.

This picture extends to the vector bundle setting.
Slope stability of a vector bundle $E \to X$ depends on a polarisation $L$ on the base of the vector bundle, and it is natural to ask how the moduli space of stable sheaves changes as one varies this polarisation.
Again, wall crossing phenomena appear: the ample cone of $X$ admits a locally finite chamber structure with linear rational walls so that slope semistability does not change within the chambers, and so the moduli space is isomorphic for different polarisations in the same chamber; see \cite{Qin93_ModuliSheavesSurfaces, EllingsrudGottsche_ModuliSpaceSheavesWallCrossing} for the case when $X$ is a surface and \cite{GrebRossTom_ModuliVectorBundles} for a discussion on higher-dimensional bases (see also \cite[Section 4.C]{HuLe}).
Analytically, Delloque \cite{delloque25hym} recently described the existence of solutions to the Hermite--Einstein equation near a solution when varying the polarisation and the complex structure, and gave a local Hitchin--Kobayashi correspondence, together with a precise description of the Harder--Narasimhan and Jordan--H\"older filtrations in the unstable and semistable cases. 

For manifolds, Tipler and the second-named author considered this question in \cite{sektnantipler25}, showing that solutions to the cscK equation are precisely captured by K-polystability, locally around a given complex structure when varying the polarisation (building on works by Sz\'ekelyhidi \cite{Szekelyhidi_deformations} and the first-named author \cite{Ortu_OSCmomentmap} in the case of a fixed polarisation). However, this seems not quite the natural setting to consider such wall crossing behaviour, as not all polarisations on the central fibre of a family may extend to the full family. This forced certain cohomology vanishing assumptions in the main results of \cite{sektnantipler25}.  In the present article, we consider these questions in a more natural setting for wall crossing phenomena for canonical metrics on manifolds, namely on fibrations over a fixed base $B$. When varying the \emph{base} polarisation, no such issues as in \cite{sektnantipler25} arise, as any polarisation on $B$ can be pulled back to any family over $B$. 

We next describe the context where we obtain our results. We work with canonical metrics and stability conditions on holomorphic submersions, which respectively arise from the scalar curvature and from K-stability. More precisely, let $\pi:(Y, H_Y) \to (B, L)$ be a holomorphic submersion of projective manifolds, where $L$ is an ample line bundle on $B$ and $H_Y$ is a relatively ample line bundle on $Y$, i.e.\ the restriction of $H_Y$ to the fibres of $\pi$ is ample.
We consider a \emph{relatively K\"ahler metric} $\omega$ in $c_1(H_Y)$, i.e.\ a closed $2$-form that restricts to a K\"ahler metric on each fibre. Such a $2$-form defines a splitting of the tangent bundle of $Y$ into a vertical and a horizontal part, where the horizontal space is defined by orthogonality with respect to $\omega$, hence it is called a \emph{symplectic connection} in the language of symplectic geometry.
In particular, holomorphic submersions generalise holomorphic vector bundles: the projectivisation of a holomorphic vector bundle is a holomorphic submersion of the type described, and a Hermitian metric on the bundle induces a relatively Fubini--Study metric on the projectivisation.

In previous papers, the authors have introduced \emph{optimal symplectic connections} as canonical relatively K\"ahler metrics on holomorphic submersions: together with Dervan, the second-named author defined the equation on fibrations with cscK fibres \cite{dervansektnan21a}, while the first-named author extended their definition to more general fibrations \cite{Ortu_OSCdeformations}.
Optimal symplectic connections are defined as solutions to a geometric PDE, the \emph{OSC equation}:
\[
p_E \left(\Delta_{\Ver}(\Lambda_{\omega_B} \gamma^*F_{\Hor})+ \Lambda_{\omega_B}\rho_{\Hor}\right) + \frac{\lambda}{2}\nu=0,
\]
where $F_{\Hor}$, $\rho_{\Hor}$ and $\nu$ are curvature quantities of the fibration.
The map $p_E$ is the projection onto a subspace of the smooth functions on $X$ that can be identified with the smooth sections of a real vector bundle $E \to B$ of holomorphic vector fields on the fibres; the definition of this bundle, and thus of the OSC equation, requires fixing a group of automorphisms which is constant on the fibres, and which is a fixed datum of our construction (see the beginning of Section \ref{sec:setup}).
Viewed as an equation on $E$, the OSC equation is a \emph {second-order PDE}.
In particular, optimal symplectic connections generalise the Hermite--Einstein equation on vector bundles \cite{dervansektnan21a}.

Previous results involving optimal symplectic connections have all shared a common feature: the base $B$ and its ample line bundle $L$ were considered fixed, while one looked for features of the equation by moving $\omega$ inside the class $c_1(H_Y)$.
This paper adopts a different point of view, inspired by variations of GIT: we are concerned with understanding what happens if we allow the polarisation $L$ to vary slightly, being deformed to $L_\varepsilon=L + \varepsilon [\beta]$, where $[\beta]$ is a line bundle whose first Chern class is that of a closed $(1,1)$-form $\beta$ on $B$.
In this paper, we relate the existence of optimal symplectic connections after perturbations of the base polarisation to an algebro-geometric stability notion called \emph{fibration stability}.
We prove the following.

\begin{theorem}\label{thm:main}
Let $(Y, H_Y) \to (B, L)$ be a holomorphic submersion admitting an optimal symplectic connection with respect to $\omega_B \in c_1(L)$. If $(Y', H_Y') \to B$ is a deformation of $Y \to B$ that is fibration stable with respect to $L_\varepsilon$, for an $\varepsilon$ such that $|\varepsilon|$ is sufficiently small, then $(Y', H_Y') \to (B, L_\varepsilon)$ admits an optimal symplectic connection with respect to $\omega_B + \varepsilon \beta$.
\end{theorem}

Introduced by the second-named author with Dervan \cite{dervansektnan19b}, fibration stability is an algebro-geometric notion of stability which builds on K-stability but is adapted to the fibration structure.
Building on the definition of K-stability, fibration stability is defined by considering a class of degenerations, called \emph{fibration degenerations}, and a numerical invariant associated with them, obtained from the leading-order terms of the adiabatic expansion of the \emph{Donaldson--Futaki} invariant.
The second-named author with Dervan \cite{dervansektnan19b}, and Hallam \cite{Hallam_geodesics} showed that the existence of an optimal symplectic connection implies that the fibration is stable in this sense.

In cases where stability and the existence of solutions to geometric PDEs are known to be equivalent, such as the Hermite--Einstein or the cscK equation, the verification of stability a priori involves computing the algebro-geometric invariants for an \emph{infinite-dimensional} space of degenerations. In our case, Theorem \ref{thm:main} gives a local Hitchin--Kobayashi type correspondence for the OSC equation, where in principle fibration stability also involves verifying the positivity of the suitable invariant for an infinite-dimensional space of degenerations.
However, our result is in fact sharper: the proof shows that the existence of an optimal symplectic connection is completely governed by a \emph{finite-dimensional} obstruction space, namely the Lie algebra $\liecpt$ of the vertical holomorphic vector fields on the holomorphic submersion $(Y, H_Y) \to (B, L)$ we begin the construction from (see Section \ref{sec:fibstab} for the details on how elements of $\liecpt$ induce fibration degenerations). Thus, in our setting, the stability condition to be verified becomes a finite-dimensional criterion.

If fibration polystability were known to be equivalent to the OSC equation, this would yield a purely algebro-geometric counterpart to our main result, namely that fibration polystability near a given fibration polystable holomorphic submersion is a finite-dimensional criterion, even when perturbing the base polarisation slightly. It is therefore natural to conjecture that this holds, also for fibrations with singularities.
\begin{conjecture}\label{conj:polystablefibs}
Suppose $(Y, H_Y) \to (B, L)$ is a polystable fibration whose vertical automorphism group has Lie algebra $\mfk$. Then for all sufficiently small deformations $(Y', H_Y') \to B$ there is a finite-dimensional space of degenerations, parametrised by a subset $W \subseteq \mfk$, such that for all sufficiently small $\varepsilon$, $(Y', H_Y') \to (B,L_{\varepsilon})$ is a polystable fibration if and only if the associated numerical invariants of the degenerations in $W$ are positive. 
\end{conjecture}
We expect this conjecture to be closely related to establishing wall-and-chamber structures for moduli spaces of polystable fibrations. However, note that this conjecture predicts a finite criterion close (in the analytic topology) to a given polystable fibration, and so does not automatically give a locally finite wall-and-chamber structure on the ample cone of $B$ for the full moduli space. This question is more subtle and is probably at best something one can hope for over surfaces, as even in the sheaf setting the local finiteness fails over higher-dimensional bases \cite[Section 2.3]{Qin93_ModuliSheavesSurfaces}.

In the context of sheaves, Gieseker stability is another prominent stability notion for constructing moduli spaces that exhibits wall crossing phenomena (see for example \cite{GrebRossTom_ModuliGiesekerSheaves}). In \cite{Hattori_f-stability}, Hattori introduced the notion of $\mf{f}$-stability: this is another version of K-stability for fibrations, distinct from fibration stability.  The definition of $\mf{f}$-stability has similarities to Gieseker stability in that it uses the full Donaldson--Futaki invariant expansion rather than the leading-order term to define stability, but note that it is necessarily different from Gieseker stability as $\mf{f}$-stability does not see any higher Chern classes. It would be interesting to consider similar questions to Conjecture \ref{conj:polystablefibs} in the context of $\mf{f}$-stability.

Going back to the results of the present work, the interesting case from the point of view of wall crossing is when the initial solution we work near has automorphisms. Indeed, in our setting, when $\pi : (Y, H_Y) \to (B, L)$ has no holomorphic vector fields in the kernel of $\pi_*$, the relevant obstruction space $\liecpt$ \emph{vanishes}. However, this immediately yields the following openness result as a special case of our construction, which is interesting in its own right.
\begin{corollary}
Let $(Y, H_Y) \to (B, L)$ be a holomorphic submersion which has no vertical holomorphic vector fields. Suppose it admits an optimal symplectic connection with respect to $\omega_B \in c_1(L)$. Then for all sufficiently small $\varepsilon >0$ and all sufficiently small deformations $(Y', H_Y') \to B$ of $(Y,H) \to B$, the submersion $(Y', H_Y') \to (B, L_\varepsilon)$ admits an optimal symplectic connection with respect to $\omega_B + \varepsilon \beta$.
\end{corollary}

We now briefly sketch the strategy of the proof of Theorem \ref{thm:main}, which is based on a perturbative technique developed by the authors in \cite{OrtuSektnan_vb, Ortu_OSCmomentmap}, building on \cite{DervanMcCarthySektnan, DervanHallam23}.
The first step is to consider the \emph{Kuranishi space} of fibrations $V_\pi$, which describes the deformations of $Y \to B$ which preserve the projection onto $B$: in this step, we consider the relatively K\"ahler metric $\omega$ on $Y$ and the K\"ahler metric $\omega_B$ on $B$ to be fixed, while we deform the complex structures compatibly.
Thus we can view the equation defining optimal symplectic connections as an equation on $V_\pi$.
The key idea of our technique is to write this equation as a \emph{moment map equation} on $V_\pi$ for the action of the group of automorphisms which preserves the solutions to the equation.
Hence, the second step consists of perturbing the relatively K\"ahler metric $\omega$ so that the optimal symplectic connection operator, when written on $V_\pi$, lands in the Lie algebra $\liecpt$ of this group (the obstruction space). This is the core technical analytic step of the proof.
The third step is to use the machinery of Dervan--Hallam \cite{DervanHallam23} for writing the moment map on the Kuranishi space using the universal deformation family.
Finally, we use the moment map flow to find a genuine solution: this is where the stability assumption is used.

We finish this introduction with some comments that highlight the relation between this and previous works. 
In \cite{Ortu_OSCmomentmap}, the first-named author proved   Theorem \ref{thm:main} \emph{when the base polarisation is fixed}.
This paper can be thought of as a generalisation of her result, where we allow the base polarisation to vary. A special case of our result is when $Y$ is the projectivisation of a vector bundle $E$. In this case, the OSC equation is equivalent to the Hermite--Einstein equation for a Hermitian metric on $E$ \cite{dervansektnan21a}. In \cite{delloque25hym}, Delloque established a local Hitchin--Kobayashi correspondence for the Hermite--Einstein equation which we therefore recover as a special case. While many of the core ideas of the proof are the same, Delloque's work features slice perturbations that may ruin holomorphicity in the family and thus makes the link between zeros of the moment map and stability more subtle. By changing the relatively K\"ahler metric by $\ddb(\phi)$ for a function $\phi$ that is globally defined on the universal family over the Kuranishi space, we never ruin holomorphicity, and it is Proposition \ref{prop:zeromm} that ensures that the $\phi$ we construct is sufficient for solving the OSC equation.
Finally, we remark that, while we use the language of projective fibrations, our results use (relatively) K\"ahler forms in the appropriate classes, so our results carry over in the non-projective setting.

\subsection*{Outline}
The paper is organised as follows. In Section \ref{sec:setup}, we recall the definition of optimal symplectic connections and of fibration stability. While most of this section is devoted to recalling preliminaries and previous results, in \S \ref{subsec:extending_osc_operator}, we explain how to extend the optimal symplectic connection operator on the whole Kuranishi neighbourhood, a novel contribution of this paper.
In Section \ref{sec:lineartheory}, we develop the linear theory and properties of the linearised operators necessary for the perturbation technique.
In Section \ref{sec:perturbations}, we carry out the actual perturbation and link existence to stability through the moment map flow.

\subsection*{Use of LLMs}
No software of generative AI or large language models were used for this article.

\subsection*{Acknowledgments} AO's postdoctoral position is funded by a grant from the G\"oran Gustafsson foundation. LMS is funded by a Starting Grant from the Swedish Research Council (grant 2022-04574) and a research stipend from the Crafoord Foundation (grant CR2024-0044, \textit{Analytic and
algebro-geometric methods for constructing canonical metrics}).

\section{Setup}\label{sec:setup}
Let $(Y, H_Y)\to (B,L)$ be a holomorphic submersion with a relatively ample line bundle $H_Y \to Y$.
We first introduce certain assumptions that restrict the class of admissible fibrations to those whose fibres satisfy a stability property defined in terms of K-stability.
We assume that:
\begin{enumerate}
\item\label{Assumption1} each fibre $Y_b$ is analytically K-semistable, which means, by definition, that it admits a degeneration to a cscK manifold $X_b$.
Moreover, we assume a compatibility with the fibration structure in the following sense: there exists a holomorphic map $\varpi:(\m{X}, \m{H}) \to (B, L) \times S$, parametrised by a disk $S$, such that for $s\ne 0$, the family $(\m{X}_s, \m{H}_s) \to B$ is isomorphic to the original fibration $\pi_Y:(Y, H_Y) \to B$ and the central fibration at $s=0$ is a family $\pi_X:(X, H_X) \to B$ whose fibres are cscK;
\item\label{Assumption2} the connected component of the identity of the automorphism groups of the fibres, $\mrm{Aut}_0(X_b, H_b)$, are all isomorphic to a given group $\autfibre$.
\end{enumerate}
We briefly explain the geometric meaning of these hypotheses.
The first hypothesis is a \emph{stability} assumption, albeit an analytic one. Throughout, we will call $X \to B$ a \emph{relatively cscK} fibration, and we will refer to it as the \emph{relatively cscK degeneration} of $Y\to B$.
The second hypothesis fixes the group $\autfibre$, which is to be considered a fixed datum of our construction. It is also equivalent to assuming that the spaces of holomorphic vector fields $H^0(X_b, T^{1,0}X_b)$ are isomorphic as Lie algebras.

A relative version of Ehresmann's theorem \cite[Proposition 4.5]{Ortu_OSCdeformations} implies that $X$ and $Y$ are diffeomorphic; we denote by $M$ the underlying smooth manifold, and we interpret their complex structures as varying.
Since the Chern classes are integral, we have that $c_1(H_X)$ coincides with $c_1(H_Y)$ as cohomology classes on $M$. Since $Y$ is a small deformation of $X$, the cohomology class $c_1(H_X)$ is of type $(1,1)$ on $Y$, so $\omega$ is a $(1,1)$-form with respect to the complex structure of $Y$ \cite[\S6.1]{huybrechts05}.
Moser's theorem \cite[Theorem 7.2]{DaSilva_Lectures_symplectic_geometry} tells us that we can modify the complex structure of $Y$ by a small diffeomorphism so that $\omega$ restricted to the fibres of $\pi_Y$ is compatible with the restriction of the complex structure. Thus we can assume that $\omega$ is relatively K\"ahler on $Y$.

As a consequence we can view $Y\to B$ and $X\to B$ as the same relatively symplectic fibration $(M, \omega) \to B$ with two different (integrable) almost complex structures $J$ and $I$
where $(\omega, I)$ restricts to a cscK on the fibres and $(\omega, J)$ is just relatively K\"ahler. The family $\m{X} \to B\times S$ corresponds to a family of complex structures $\{J_s\}$ on $(M, \omega) \to B$, such that for $s \ne 0$, $J_s$ is isomorphic to $J$ and $J_0$ is isomorphic to $I$.

\subsection{Splitting of the function space}
Let $\omega$ be the relatively K\"ahler form on $X \to B$. Then $\omega$ induces a horizontal connection on $X$, i.e.\ a splitting of the tangent space into a vertical and horizontal space
\[
TX = \Ver \oplus \Hor^\omega,
\]
where the vertical tangent space is given by the tangent space at every fibre and the horizontal tangent space $\Hor^\omega \cong \pi^* TB$ is defined as the $\omega$-orthogonal space to $\Ver$. Note that also that this splitting extends to all tensor and exterior powers of $TX$ and $T^*X$.
In the language of symplectic geometry, $\omega$ is called a \emph{symplectic connection}.

The relatively K\"ahler metric $\omega$ also induces a splitting on the function space $C^\infty(X, \bb{R})$ into three pieces, in a way that takes into account the fibration structure and the fact that $\omega$ is relatively cscK.
We initially split just using that $\omega$ is symplectic on the fibres. Given a function $\varphi \in C^\infty(X, \bb{R})$, we can integrate  over the fibres of $\pi$ to obtain a function in $C^\infty(B, \bb{R})$.
Thus we have an initial splitting
\[
C^\infty(X, \R) = C^\infty(B, \bb{R}) \oplus C^\infty_0(X, \bb{R}),
\]
where $C^\infty_0(X, \bb{R})$ is the space of functions that have fibrewise mean value zero. 

A key step in the construction of optimal symplectic connections is that we can further split this space, and this is where the relatively cscK condition enters.
Consider the vertical Lichnerowicz operator,
\begin{equation*}
\m{D}_{\Ver}^*\m{D}_{\Ver} : C^\infty(X, \bb{R}) \to C^\infty(X, \bb{R}),
\end{equation*}
defined fibrewise as $\left( \m{D}_{\Ver}^*\m{D}_{\Ver} \varphi \right)|_{X_b} = \m{D}_b^*\m{D}_b \left. \varphi\right|_{X_b}$. This is a real operator since the fibrewise metric is cscK on $X \to B$. For each $b\in B$, let $E_b$ be the kernel $\mrm{ker}_0(\m{D}_b^*\m{D}_b)$ of holomorphy potentials on the fibre $X_b$ with mean value zero with respect to $\omega_b$.
Thanks to the assumption \ref{Assumption2}, which implies that the complex dimension of the space $H^0(X_b, T^{1,0}X_b)$ of holomorphic vector fields on $X_b$ is independent of $b$, the spaces $E_b$ can be viewed as fibres of a real vector bundle $E \to B$, see  \cite[\S3.1]{dervansektnan21a} and \cite[\S2.3]{Hallam_geodesics}.
The space of smooth global sections of $E$, denoted by $C^\infty(E)$, is given by the kernel of $\m{D}_{\Ver}^*\m{D}_{\Ver}$ over the fibrewise mean value zero functions. 
In particular, $E_b$ can be viewed as the vector space of all K\"ahler potentials $\varphi_b$ on $X_b$ of mean value zero for which $\omega_b + i\del\delbar\varphi_b$ is still cscK \cite[Lemma 2.7]{Hallam_geodesics}.

The upshot is that we can split $C^\infty_0(X)$ as
\begin{equation*}
C^\infty_0(X, \bb{R}) = C^\infty(E) \oplus C^\infty_R(X),
\end{equation*}
where $C^\infty_R(X)$ is the fibrewise $L^2$-orthogonal complement with respect to the fibre metric $\omega_b$.
So we obtain
\begin{equation}\label{Eq:splitting_function_space}
C^\infty(X, \bb{R}) = C^\infty(B) \oplus C^\infty(E)\oplus C^\infty_R(X).
\end{equation}
We denote by $p_E : C^\infty(X) \to C^\infty(E)$ the projection. Note that since $X$ and $Y$ are diffeomorphic, this splitting carries over to $Y$.

\subsection{Optimal symplectic connections}\label{Subsec:OSC}
The definition of optimal symplectic connections involves various curvature quantities associated to a relatively K-semistable fibration $Y \to B$, as well as a description of the complex structure of $Y$ as a deformation of the one on the relatively K-polystable degeneration $X$.
Deformations of the complex structure of a K\"ahler manifold are as discussed in \cite{Szekelyhidi_deformations,Bronnle_PhDthesis,Ortu_OSCmomentmap}; here we recall the theory of deformations which preserve the fibration structure.
Let $I$ be the reference complex structure on $X$.
We begin by considering the space $\scr{J}_\pi$ of almost complex structures on $X$ compatible with $\omega$ and such that $\dd\pi \circ J = J_B \circ \dd\pi$.
The tangent space at $I$ to $\scr{J}_\pi$ can be identified with
\[
T_{I}^{0,1}\scr{J}_\pi = \set*{\left.\alpha \in \Omega^{0,1}(\Ver^{1,0}) \right| \omega_F (\alpha\cdot, \cdot) + \omega_F (\cdot, \alpha\cdot) = 0},
\]
where $\omega_F$ is the vertical part of $\omega$.
We can write an element $\alpha \in T_{J}^{0,1}\scr{J}_\pi$ in local holomorphic coordinates as
\[
\alpha = \alpha^a_{\ \bar{b}} \del_{w^a}\otimes \dd \bar{w}^b + \alpha^a_{\ \bar{j}}\del_{w^a}\otimes \dd \bar{z}^j.
\]
It follows from \cite[Lemma 4.1]{Ortu_OSCdeformations} that
\begin{equation}\label{Eq:local_coords_deformations}
\alpha^{a}_{\ \bar{j}} = \alpha^a_{\ \bar{c}}(\omega_{F})^{d\bar{c}} (\omega)_{d\bar{j}}.
\end{equation}
Consider the map
\begin{equation*}
\begin{aligned}
P_{\Ver}:C^\infty_0(X, \bb{R}) &\longrightarrow T_{I}^{0,1}\scr{J}_\pi \\
\varphi &\longmapsto \delbar (\mrm{grad}^{\omega_F}\varphi)^{1,0}.
\end{aligned}
\end{equation*}
Let $\widetilde{H}^1_{\Ver}$ be the kernel of the operator
\[
\square_{\Ver} = P_{\Ver}P_{\Ver}^* + (\delbar^*\delbar)^2,
\]
where the adjoint is computed with respect to any K\"ahler metric on $X$ which restricts to $\omega_F$ vertically.  The operator $\square_{\Ver}$ is fibrewise elliptic because $P_{\Ver}P_{\Ver}^*$ is elliptic in the fibre direction, and globally elliptic because $(\delbar^*\delbar)^2$ is.
The space $\widetilde{H}^1_{\Ver}$ is the space of integrable first-order deformations of $I$.

We next consider the group $K_\pi$ of biholomorphisms of $I$ which restrict to an isometry on each fibre, with respect to the fibrewise metric defined by $(\omega, I)$. This group acts on $\widetilde{H}^1_{\Ver}$ by pullback.
The following theorem is a fibrewise version of the Kuranishi Theorem, which was first proved by Kuranishi for complex manifolds \cite{Kuranishi_family_cpx_str}, then extended to the case of compatible complex structures by Chen--Sun \cite{ChenSun_CalabiFlow}, and to fibrations by the first-named author \cite{Ortu_OSCmomentmap}.

\begin{theorem}[{\cite[Theorem 4.7]{Ortu_OSCdeformations}}]\label{Thm:relative_Kuranishi}
There exists a neighbourhood of the origin $V_\pi \subset \widetilde{H}^1_{\Ver}$ and a $K_\pi$-equivariant map
\begin{equation}\label{Eq:rel_Kuranishi_map}
\Phi : V_\pi \rightarrow \scr{J}_\pi
\end{equation}
such that:
\begin{enumerate}
\item $\Phi(0) = I$;
\item If $v_1, v_2 \in V_\pi$ and $v_1 \in K_b^{\bb{C}}\cdot  v_2$, and if $\Phi (v_1)$ is integrable, then $\Phi(v_1)$ and $\Phi(v_2)$ are isomorphic;
\item For any $J \in \scr{J}_\pi$ integrable close to $I$, there exists $J'$ in the image of $\Phi$ such that, for all $b$, $J_b'$ is isomorphic to $J_b$;
\item $\mrm{Scal}_{\Ver}\left(\omega_X, \Phi(x)\right) \in C^\infty(E, I)$.
\end{enumerate}
\end{theorem}

Once we have the descriptions of the deformations of the complex structure, we can move on to describing the curvature quantities involved in the definition of optimal symplectic connections.
The symplectic connection $\omega$ determines the following curvature quantities:
\begin{enumerate}
\item the curvature $\rho$ of the Hermitian connection induced by $(\omega, I)$ on the top wedge power $\ext{m}\Ver$. We will primarily consider its purely horizontal part $\rho_{\Hor}$;
\item the \emph{symplectic curvature}, which is a $2$-form on $B$ with values in the fibrewise Hamiltonian vector fields defined for $v_1, v_2 \in \mf{X}(B)$ as
\begin{equation*}
F_{\Hor}(u_1, u_2) = [u_1^\sharp, u_2^\sharp]^{\mrm{vert}},
\end{equation*}
where $u_j^\sharp$ denotes the horizontal lift. Let $\gamma$ be the map which associates to a fibrewise Hamiltonian vector field its fibrewise Hamiltonian function with fibrewise mean value zero.
Pulling back $F_{\Hor}$ via $\gamma$ gives a $2$-form  $\gamma^*F_{\Hor}$ on $B$ with values in $C^\infty_0(Y, \bb{R})$, and we pull it back to $Y$.
It is related to the symplectic connection as follows \cite[\S3.2]{dervansektnan21a}:
\begin{equation*}
\omega_{\Hor} = (\gamma^*F_{\Hor}) + \pi^*\beta,
\end{equation*}
where $\beta$ is a $2$-form on $B$;
\item the curvature of the deformation family, denoted by $\nu$, which is defined as follows. On each fibre $X_b$ of the relatively cscK degeneration $X \to B$, let $\widetilde{H}^1_b$ be the space of integrable first-order deformations and $V_b$ the Kuranishi space described in Theorem \ref{Thm:relative_Kuranishi}. Let $v_b \in \widetilde{H}^1_b$ and denote by $\mbf{v}_b$ a vector field on $V_b$ such that $\mbf{v}_b\vert_{0} = v_b$. For any $f \in \mf{k}_b$ let
\[
A_f v_b := -(\m{L}_{\mrm{grad}^\omega f} \mbf{v}_b)\vert_0.
\]
We define $\nu_b$ as
\begin{equation*}
\langle \nu_b(v_b), f \rangle = \frac{1}{2}\Omega_0(A_f v_b, v_b).
\end{equation*}
In particular, $\nu_b$ is the moment map for the action of the group $K_b$ on the tangent space at the origin to $V_b$.
Thus we can define a global section $\nu$ of the vector bundle $E \to B$ of relatively holomorphy potentials of $X \to B$, as
\begin{equation}\label{Eq:map_nu_relative}
\nu(b) = \nu_b(v_b).
\end{equation}
In the following, given $x \in V_\pi$, $v \in \widetilde{H}^1_{\Ver}$, we will write $\nu_x(v)$
when we want to underline the dependence of the map $\nu$ on the complex structure $\Phi(x)$ and on the deformation $v$.
\end{enumerate}
We can now give the definition of an optimal symplectic connection as in \cite[Definition 3.3]{Ortu_OSCdeformations}. 
\begin{definition}
A relatively K\"ahler metric $\omega$ on $Y \to B$ is called an \emph{optimal symplectic connection} if the curvature quantities $\m{F}_\Hor$, $\rho_\Hor$ and $\nu$ satisfy the equation
\begin{equation}\label{Eq:OSC}
p_E \left(\Delta_{\Ver}(\Lambda_{\omega_B} \gamma^*F_{\Hor})+ \Lambda_{\omega_B}\rho_{\Hor}\right) + \frac{\lambda}{2}\nu=0,
\end{equation}
for a positive number $\lambda$.
\end{definition}

In particular, the equation \eqref{Eq:OSC} defining optimal symplectic connections, called the optimal symplectic connection (OSC) equation, is a second-order elliptic equation on the vector bundle $E \to B$, see \cite[\S5.3]{Ortu_OSCdeformations}.
It arises as the subleading-order term in the expansion of the scalar curvature, as shown by the following result; the scalar curvature expansion is \cite[Proposition 5.4]{Ortu_OSCdeformations}, while the second result is simply the expansion of the volume form.
\begin{proposition}\label{prop:expansions}
\begin{enumerate}
\item By choosing $s^2 = \lambda k^{-1}$ for $\lambda >0$, the scalar curvature of $(\omega_k, J_s)$ admits an expansion
\[
\Scal(\omega_k, J_s) = \widehat{S}_b + k^{-1}\left( \psi_B + p_E(\Delta_{\Ver} (\Lambda_{\omega_B} \omega_{\Hor}) + \Lambda_{\omega_B} \rho_{\Hor}) + \frac{\lambda}{2} \nu + \psi_R\right) + O\left(k^{-3/2}\right).
\]
\item The volume of the K\"ahler form $\omega_k$ admits the following expansion in powers of $k$:
\begin{equation}\label{eq:expansions}
\omega_k^{n+m} = k^n \binom{n+m}{n}\omega^m\wedge \omega_B^n + k^{n-1}\binom{n+m}{n-1}\omega^{m+1}\wedge\omega_B^{n-1}+ \Ok{n-2}.
\end{equation}
\end{enumerate}
\end{proposition}

\subsubsection{The group $\cptgp$}\label{sec:cptgp}
We conclude this overview by describing the group of automorphisms of the OSC equation \cite[\S 3.3]{Ortu_OSCmomentmap}.
Let us consider the group of \emph{relative automorphisms} of the fibration $X \to B$, i.e.\ the automorphisms that preserve the projection:
\[
\mrm{Aut}(\pi_X) = \set*{f \in \mrm{Aut}(X, H_X) \mid \pi_X \circ f = \pi_X},
\]
which is the complexification of $K_\pi$.
Let us denote by $\mf{h}_\pi$ the Lie algebra of $\mrm{Aut}(\pi_X)$ and by $\mf{k}_\pi$ the Lie algebra of $K_\pi$. An element in $\mf{h}_\pi$ can be interpreted as a holomorphic vector field which vanishes somewhere and whose flow lies in $\mrm{Aut}(\pi_X)$. Similarly, an element of $\mf{k}_\pi$ is a holomorphic vector field which corresponds to a Killing vector field under the identification of the real tangent bundle $T_{\bb{R}}X$ with the holomorphic tangent bundle $T^{1,0}X$.

Let now $\pi_Y:(Y, H_Y)\to (B,L)$ be a fibration admitting a degeneration to $\pi_X:(X, H_X)\to (B,L)$ and let $V_\pi$ be the Kuranishi space of $\pi_X$.
Let $(\m{X}, \m{H})\to (B, L)\times S$ be the degeneration family. The family of complex structures $\{J_s\}$ with $J_0=I$ corresponds to a family $\{y_s\}$ of points in $V_\pi$ such that $y_0$ is the origin of $V_\pi$.
Let $v$ be the tangent vector at the origin of $V_\pi$ that represents the degeneration family, i.e.\
\begin{equation}
\label{eq:v}
v = \del_s \vert_{s=0} y_s.
\end{equation}
The vector $v$ is a fixed datum in the definition of an optimal symplectic connection, in the sense that writing the equation for a fibration $Y \to B$ degenerating to $X \to B$ is equivalent to writing the equation for $v$ tangent to the Kuranishi space.
Therefore, we need to consider the stabiliser of $v$ for the action of $K_\pi$, which is the compact Lie group
\begin{equation}\label{eq:cptgp}
\cptgp := \set*{f \in K_\pi \mid f^*v = v}.
\end{equation}
We denote its complexification by
\begin{equation}\label{Eq:autom_group_genOSC}
\cpxgp := \cptgp^{\bb{C}}.
\end{equation}

We also denote by $\liecpt$ the Lie algebra of $\cptgp$: an element of $\liecpt$ can be interpreted as a fibrewise holomorphy potential with respect to the fibrewise metric $(\omega, I)$, i.e.\ an element of $C^\infty(E),$ such that the flow of the corresponding vector field preserves $v$.

From \cite[Lemma 3.8]{Ortu_OSCmomentmap}, we have that if $\omega$ is an optimal symplectic connection and $f \in \cpxgp$, then $f^*\omega$ is an optimal symplectic connection.
Moreover, if $\varphi$ is a fibrewise $I$-holomorphy potential whose flow of the gradient lies in $\cpxgp$, then $\varphi$ is in the kernel of the linearisation $\widehat{\m{L}}$.
Hence $\cpxgp$ can be described as the automorphism group of the solutions to the OSC equation.

\subsection{The space $V_\pi^+$}

We now describe the subspace of $V_\pi$ which parametrises relatively K-semistable fibrations with smooth fibres admitting a degeneration to a relatively cscK fibration.
This allows us to restrict to a subspace of the relative Kuranishi space where it makes sense to write the OSC equation.
Recall from our Assumption \ref{Assumption2} that the connected component of the identity of the automorphism groups of the fibres of the central relatively cscK fibration, $\mrm{Aut}_0(X_b, H_b)$, are all isomorphic to a given group $\autfibre$.

The following result combines \cite[Lemma 3.7]{Ortu_OSCmoduli} and \cite[Lemma 4.3]{Ortu_OSCmomentmap}.

\begin{lemma}\label{Lemma:openness_setting}
There exists a locally closed subvariety $V_\pi^+$ of the relative Kuranishi space $V_\pi$ such that, for any $y'\in V^+_\pi$ the fibration $Y'=(M, \omega, \Phi(y'))\to B$ degenerates to a fibration $X'=(M, \omega, I') \to B$ satisfying the following properties:
\begin{enumerate}
\item $(\omega, I')$ is relatively cscK;
\item the groups $\mrm{Aut}(X'_b, H_b')$ are isomorphic to $\autfibre$ for all $b \in B$.
\end{enumerate}
Moreover, the action of $\cptgp$ preserves $V_\pi^+$.
\end{lemma}
From Lemma \ref{Lemma:openness_setting}, to any point $y \in V_\pi^+$ we can associate a pair $(x_y, v_y) \in TV_\pi$ where $\Phi(x_y)$ is relatively cscK.
We can then write the OSC equation \eqref{Eq:OSC} as
\begin{equation}\label{Eq:OSCfindim}
p_{E(x_y)}\left( \Delta_{\Ver}(\Lambda_{\omega_B} (\gamma^*F_{\m{H}}))+ \Lambda_{\omega_B}\rho_{\m{H}}\right) + \frac{1}{2}\nu_{x_y}(v_y)=0.
\end{equation}
We denote the \osc operator on the left-hand side by $OSC(\omega,y)$.
Since the groups $\mrm{Aut}(X'_b, H_b')$ are isomorphic to $\autfibre$ for all $b \in B$, the vector bundles $E(x_y)$ are isomorphic for every $y \in V_\pi^+$.
Hence we can write the optimal symplectic connection operator as
\[
OSC(\omega,y) = p_E\left( \Delta_{\Ver}(\Lambda_{\omega_B} (\gamma^*F_{\m{H}}))+ \Lambda_{\omega_B}\rho_{\m{H}}\right) + \frac{1}{2}\nu_{x_y}(v_y).
\]

\subsection{Extending the \osc operator on $V_\pi$}\label{subsec:extending_osc_operator}
As $V_\pi^+ \subset V_\pi$ may be singular, it is convenient from the point of view of analysis to extend the operator to all of $V_{\pi}$. We now explain how the optimal symplectic connection operator $OSC(\omega,y)$ can be extended to a differential operator on the whole $V_\pi$.
In order to extend it outside of $V_\pi^+$, we need to consider two features:
\begin{enumerate}
\item there are points in $V_\pi$ which correspond to fibrations that \emph{do not degenerate} to a relatively cscK fibration with the given fibrewise automorphism group;
\item $V_\pi$ is an open neighbourhood in the Kuranishi space of $X$, thus there are points in $V_\pi$ which represent \emph{non-integrable} first-order deformations of the complex structure of $X$.
\end{enumerate}
To address both problems, we extend the \osc operator to a differential operator that does not carry the same geometric meaning, but which we will use to carry out the perturbation and the analytic estimates described in Section \ref{sec:lineartheory}.

We start by addressing the first of these issues.
Let $Y \to B$ be a holomorphic submersion degenerating to a relatively cscK fibration $X \to B$, with relatively K\"ahler metric $(\omega, J)$.
To extend it to an operator on the whole $V_\pi$, we need to look more closely at how the optimal symplectic connection operator is defined.
This is the sum of two operators:
\begin{align*}
\Theta_1= p_{E}\left( \Delta_{\Ver}(\Lambda_{\omega_B} (\gamma^*F_{\m{H}}))+ \Lambda_{\omega_B}\rho_{\m{H}}\right),&\\
\Theta_2= \frac{1}{2}\nu(v_y)&,
\end{align*}
which we extend separately.

\subsubsection{Extending $\Theta_1$}
The operator $\Theta_1$ is obtained by expanding the scalar curvature of $\omega_k$ in inverse powers of $k$ and projecting the subleading-order term onto $C^\infty(E)$.
Let $Y'\to B$ be any deformation of $Y \to B$, and we assume it to be integral (we explain how to deal with non-integrable deformations further below): the curvature quantities inside the parentheses are well defined on $Y'$, so the only thing we need to explain is how to take the projection $p_E$.

Since the underlying smooth manifold of $Y'$ is the same as that of $Y$ and $X$, we can induce on $Y'$ the splitting of the smooth functions on $X$ into $C^\infty(B)$, $C^\infty(E)$ and $C^\infty_R(X)$.
Without extra assumptions on $Y'$ degenerating to a relatively cscK fibration, the geometric meaning of $C^\infty(E)$ is not carried over to $Y'$, but the projection onto it as a space of functions is still well defined.
Therefore the operator $\Theta_1$ can be extended to $V_\pi$.

\subsubsection{Extending $\Theta_2$}\label{subsec:extension_v}
We now turn our attention to $\Theta_2$.
In order to extend $\Theta_2$ to $V_\pi$, we first need to define the vector field $v_y$ for $y$ outside of $V_\pi^+$ in a way that varies continuously with $y$.
Let $\m{N}$ be a tubular neighbourhood of $V_\pi^+$ in $\widetilde{H}^1_\pi$.
Up to shrinking $V_\pi$, we can assume that $V_\pi$ is contained in $\m{N}$.
Let
\[
r : \m{N} \to V_\pi^+
\]
be the retraction map.

Then, for $y \in V_\pi$ outside of $V_\pi^+$, we consider the vector field obtained by taking $r(y)$ and degenerating it to the corresponding $(x_{r(y)}, v_{r(y)})$ given by Lemma \ref{Lemma:openness_setting}.
Since the retraction map is continuous, the map that associates $v_{r(y)}$ to $y$ is continuous.

Since $\nu$ is defined on the whole $\widetilde{H}^1_{\m{V}}$, we can extend $\Theta_2$ to $V_\pi$.

\subsubsection{Non-integrable deformations}
We now address the second problem, namely how to deal with non-integrable deformations.
Let now $Y' \to B$ be a deformation of $Y \to B$, without assuming that the fibres are analytically K-semistable and without assuming that the complex structure $J'$ of $Y'$ is integrable.
We can still consider the Hermitian metric induced by the symplectic form $\omega_k = \omega + k\omega_B$ and the almost complex structure $J'$, and thus take its Chern scalar curvature.

It follows from Proposition \ref{prop:expansions} that $OSC(\omega,y)$ is obtained as the projection onto $C^\infty(E)$ of the subleading-order term of the expansion in $k$ of the scalar curvature: in the non-integrable case, we consider the expansion of the Chern scalar curvature of $(\omega_k, J')$.
We can then define $OSC(y')$ as the projection onto $C^\infty(E)$ of the subleading-order term of the Chern scalar curvature.

\bigskip

The upshot of the above is the following.
\begin{lemma}
\label{lem:changeinoscoperator}
With the above extensions of $\Theta_1$ and $\Theta_2$, let $\Theta_i(y,\omega_B)$ denote the operator associated with $y \in V_{\pi}$ and a K\"ahler form $\omega_B \in \Omega^{1,1}(B)$. Let  $U$ be a sufficiently small ball about $\omega_B$ in the space of closed $(1,1)$-forms on $B$. After possibly shrinking $V_{\pi}$,  there exists, for each $l$, a $C>0$ such that if $y,y' \in V_{\pi}$ and $\omega_B' \in W$, then 
$$
\| \Theta_i(y',\omega_B') - \Theta_i(y,\beta) \|_{W^{l,2}} \leq C (\|y'-y\| + \|\omega_B'-\omega_B\|)
$$
for both $i$, where we are using any fixed norm on $V_{\pi}$ and $\Omega^{1,1}(B)$.
\end{lemma}

\subsection{Stability of fibrations}\label{sec:fibstab}
We recall the notion of fibration degenerations and of fibration stability, introduced by the second-named author and Dervan \cite{dervansektnan19b} and further developed by Hallam  \cite{Hallam_geodesics}.
Fibration stability is a stability condition whose definition is analogous to that of K-stability, in the sense that it involves a class of degenerations, called \emph{fibration degenerations}, and a numerical invariant associated with them.
The fibration structure is taken into account in the notion of a fibration degeneration, which is essentially a test configuration that preserves the fibration structure.
Similarly, the numerical invariant is derived from the adiabatic expansion of the Donaldson--Futaki invariant on the total space.
\begin{definition} 
A \emph{fibration degeneration} for a fibration $(Y, H_Y) \to (B,L)$ is the data of:
\begin{enumerate}
\item a variety $\m{Y}$ together with a flat projective morphism $\m{Y} \to B \times \bb{C}$ with connected fibres and equivariant with respect to a $\bb{C}^*$-action on $\bb{C}$;
\item A $\bb{C}^*$-equivariant line bundle $\m{H} \to \m{Y}$ that is relatively ample over $B \times \bb{C}$;
\item An isomorphism $(\m{Y}_1, \m{H}_1) \simeq (Y, H^r)$ as fibrations over $B$.
\end{enumerate}
A fibration degeneration is called \emph{trivial} if there exists a $\bb{C}^*$-equivariant isomorphism $\m{Y} \simeq Y \times \bb{C}$ with respect to the trivial $\bb{C}^*$-action. A fibration degeneration is called a \emph{product} fibration degeneration if there exists a $\bb{C}^*$-equivariant isomorphism $\m{Y} \simeq Y \times \bb{C}$ where the action is not necessarily trivial.
\end{definition}

To associate a fibration degeneration with a numerical invariant, we consider the family $(\m{Y}, \m{H}_k=\m{H} + kL) \to \bb{C}$ obtained by composing the morphism to $B \times \bb{C}$ with the projection to the second factor.
This is a test configuration for $Y$ with respect to the polarisation $H_Y + kL$ for each $k \gg 0$, hence we can consider the Donaldson--Futaki invariant of this test configuration, defined as follows.
Consider the following expansions for the dimension of $H^0(\m{Y}, \m{H}_k^j\vert_0)$ and for the weight $w_j$ of the induced action of $\bb{C}^*$ on $H^0(\m{Y}, \m{H}_k^j\vert_0)$:
\[
\begin{aligned}
\dim H^0(\m{Y}, \m{H}_k^j\vert_0) &= a_0j^n + a_{1}j^{n-1} + O\left(j^{n-2}\right)\\
w_j &= b_0 j^{n+1} + b_1j^{n} + O\left(j^{n-1}\right),
\end{aligned}
\]
where the coefficients $a_j$ and $b_j$ depend on $k$.
The \emph{Donaldson--Futaki} invariant \cite{DonaldsonToric02} of the test configuration $(\m{Y}, \m{H}_k=\m{H} + kL)$ is the number
\[
\DF(\m{Y}, \m{H}_k) := \frac{a_1b_0-a_0b_1}{a_0^2}.
\]

Since all the coefficients of the $j$-expansions above depend on $k$, we can expand the Donaldson--Futaki invariant in powers of $k$ as follows:
\begin{equation}\label{Eq:DF_invariant_expansion}
\DF(\m{Y}_k, \m{H} + k L) = W_0 + k^{-1}W_1 + \Ok{-2}.
\end{equation}

For defining stability of fibrations, we introduce the concept of the \emph{normalisation} of a test configuration.
If $(\m{X}, \m{L})$ is a test configuration, one can define the normalisation of $(\m{X}, \m{L})$ by taking the normalisation $\widetilde{\m{X}}$ of $\m{X}$ as a variety and the pullback of $\m{L}$ to $\widetilde{\m{X}}$. The normalisation is again a test configuration for $(X, L)$ \cite[\S 5]{RossThomas07}, and so the same is true for a fibration degeneration.

\begin{definition}\label{Def:fibration_stability}
We say that the fibration $(Y, H_Y) \to (B, L)$ is
\begin{enumerate}
\item \emph{semistable} if $W_0 \ge 0$ and when $W_0 = 0$ then $W_1 \ge 0$ for all fibration degenerations $(\m{Y}, \m{H}) \to B \times \bb{C}$;
\item \emph{stable} if it is semistable and when $W_0 = 0$ and $W_1 = 0$, then there exists an open subset $U \subseteq B$ whose complement has codimension at least 2 such that the fibration degeneration normalises to a trivial fibration degeneration over $U$;
\item \emph{polystable} if it is semistable and when $W_0 = 0$ and $W_1 = 0$, then there exists an open subset $U \subseteq B$ whose complement has codimension at least 2 such that the fibration degeneration normalises to a product fibration degeneration over $U$.
\end{enumerate}
\end{definition}

The classical Futaki invariant on a polarised manifold $(X,L)$ is given by
\[
\mrm{Fut}(\sigma_h) = \int_X (\Scal(\omega)-\widehat{S})h \omega^{n},
\]
where $\sigma_h \in \mf{h}_0$ and $h$ is its holomorphy potential. We have the following result \cite{DonaldsonToric02} (see also \cite{LegendreLocalisation21} for a generalisation) relating it to the Donaldson--Futaki invariant.
\begin{theorem}\label{Thm:classical_Futaki_equal_DF}
When the central fibre is smooth, the Donaldson--Futaki invariant satisfies
\[
\frac{\DF(\m{X}, \m{L})}{n!} = -\pi \mrm{Fut}(\sigma_h),
\]
where $\sigma_h$ is the holomorphic vector field generating the $\bb{C}^*$-action.
\end{theorem}
In particular, when looking at a fibration degeneration with smooth central fibre, all the quantities depend on $k$, and we can relate the terms $W_0$, $W_1$ to the expansion of Proposition \ref{prop:expansions} of the scalar curvature in powers of $k$. All fibration degenerations considered here will be of this form.

We end the section by explaining the way that fibration stability will enter into our construction and which fibration degenerations we consider. Suppose $y \in V_{\pi}$ is a point in the Kuranishi space about some $(Y,H) \to (B,L)$ that carries a solution to the OSC equation (in practice, $y$ will always be a point in $V_{\pi}^+$). Recall that the group $K_{\pi,v}$ acts on the Kuranishi space and its complexification $G_{\pi,v}$ admits a local action. Given $\sigma \in \liecpt$, let $y_s = \exp(is \sigma )\cdot y$, which is a point in the same $G_{\pi,v}$-orbit as $y$, and let $J_s$ be the corresponding almost complex structure. Suppose now that $\sigma \in \liecpt$ is such that the $y_s$ exist for all $t \geq 0$ and the limit $y_{\infty} = \lim_{s \to \infty} y_s$ exists. Extending the corresponding family of complex structures $J_s$ in an $S^1$-invariant way, we obtain a family $\mathcal{Y} \to B \times \mathbb{C}$ whose central fibre is a smooth fibration with almost complex structure corresponding to $y_{\infty}$. The $\mathbb{C}^*$-action generated by $\sigma$ fixes $y_{\infty}$ and so this is a fibration degeneration. The fibration degenerations that enter in our construction will all arise in this way, and their Donaldson--Futaki invariants can then be calculated from the Futaki invariant at the complex structure corresponding to $y_{\infty}$ through Theorem \ref{Thm:classical_Futaki_equal_DF}.

\section{Linear theory}\label{sec:lineartheory}
In this section, we explain how the linearisation of the OSC equation behaves when we change the base metric $\omega_B$ to $\omega_B + \varepsilon \beta$, with $|\varepsilon| \ll 1$ and $\beta$ a $(1,1)$-form on $B$.

\subsection{Linearisation of the \osc equation}
We begin by recalling the mapping properties of the linearisation of the OSC equation \eqref{Eq:OSC} for a fixed base polarisation. Considered as an operator acting on sections of the vector bundle $E \to B$, this is an elliptic operator. 
One way to view the linearisation is that it arises by expanding the scalar curvature of the K\"ahler metric $(\omega_k, J_s)$ in inverse powers of $k$ and powers of $s$ and then relating the two parameters to obtain a single expansion. The left-hand side of \eqref{Eq:OSC} is the projection to $C^\infty(E(\omega, I))$ of the subleading-order term of this expansion of the scalar curvature.
Note that the equation with $\nu=0$ is the condition for an optimal symplectic connection in the sense of \cite{dervansektnan21a}, where all the fibres are required to be cscK. The linearisation of the OSC equation is then the corresponding term in the expansion of the linearisation of the scalar curvature.

At a solution the linearisation is given by the operator $\widehat{\m{L}}$ that we now define; see \cite[\S5.3]{Ortu_OSCdeformations}. Let 
\begin{equation}\label{Eq:operator_L}
\widehat{\m{L}} = \m{R}^*\m{R} + \m{A}^*\m{A}
\end{equation}
where, for $\varphi \in C^{\infty}(E)$,
\begin{equation}\label{Eq:operator_R}
\m{R}(\varphi) = \delbar_B \nabla_{\Ver}^{1,0} \varphi
\end{equation}
and
\begin{equation}\label{Eq:operator_mA}
\m{A}(\varphi) = \dd_0\Phi\left(A_{\varphi} v\right).
\end{equation}
The adjoints are computed with respect to $\omega_F + \omega_B$, and $v$ is the vector field in Equation \eqref{eq:v} associated to the degeneration. In Equation \eqref{Eq:operator_R}, the term $\nabla_{\Ver}^{1,0} \varphi$ is a smooth section of the holomorphic tangent bundle; the vertical part of $\delbar \nabla_{\Ver}^{1,0} \varphi$ vanishes automatically since $\varphi \in C^\infty(E)$ and the horizontal part is denoted by the expression \eqref{Eq:operator_R}.

The operator \eqref{Eq:operator_R} admits the following description, see \cite[\S4.3]{dervansektnan21a}. Let $\m{D}_k^*\m{D}_k$ be the Lichnerowicz operator with respect to the K\"ahler metric $\omega_k$. It admits a power series expansion in negative powers of $k$:
\begin{equation*}
\m{D}_k^*\m{D}_k = \m{L}_0 + k^{-1}\m{L}_1 + O\left(k^{-2}\right),
\end{equation*}
where $\m{L}_0$ is the \emph{vertical} Lichnerowicz operator $\m{D}_{\Ver}^*\m{D}_{\Ver}$. Then if $\varphi, \psi \in C^{\infty}(E)$ are fibrewise holomorphy potentials, we have that
\begin{equation*}
\int_X \varphi \m{L}_1(\psi) \omega^m \wedge \omega_B^n = \int_X \langle \m{R}\varphi, \m{R}\psi \rangle_{\omega_F+\omega_B} \omega^m\wedge \omega_B^n.
\end{equation*}
This means that the operator $\m{R}^*\m{R}$ can actually be seen as $p_E \circ \m{L}_1$ restricted to $C^\infty(E)$. The kernel of $\m{R}$, and thus of $\m{R}^*\m{R}$, consists of fibrewise holomorphy potentials which are global holomorphy potentials on $X$ with respect to $\omega_k$, and is independent of $k$.

The operator \eqref{Eq:operator_mA} can be described through the equation
\begin{equation}\label{Eq:linearised_relative_map_nu}
\langle \dd_v \nu (\m{L}_{\nabla_{\Ver}{\varphi}}v), \psi \rangle = \int_X \langle \dd_0 \Phi \left(A_{\varphi}v\right), \dd_0 \Phi\left(A_\psi v\right) \rangle_{\omega_F} \omega_F^m \wedge \omega_B^n,
\end{equation}
where $\varphi, \psi \in C^\infty(E)$.
A function $\psi \in C^\infty(E)$ is in the kernel of $\widehat{\m{L}}$ if and only if $\psi$ is in the Lie algebra $\liecpt$ described in \S \ref{sec:cptgp}.

We have an identification of $C^{\infty}(E)$ with $\Gamma(E)$, the smooth sections of a vector bundle $E \to B$. Let $W^{l,2}(E)$ denote the Hilbert space of sections all of whose weak derivatives up to order $l$ are in $L^2$, where we use $\omega_F^m \wedge \omega_B^n$ as the volume form.
\begin{proposition}
\label{prop:linbounds}
The operator $P: W^{l+2,2}(E) \times \liecpt \to W^{l,2}(E)$ given by
$$
(\phi, h) \mapsto \widehat{\m{L}}(\phi) - h
$$
 admits a bounded right-inverse $Q : W^{l,2}(E) \to W^{l+2,2}(E) \times \liecpt$.
\end{proposition}
This follows because of the bound 
\begin{align}
\label{eq:mLbound}
\| \phi \| \leq C \| \widehat{\m{L}}(\phi) \|
\end{align}
for all $\phi$ which are orthogonal to $\ker \widehat{\m{L}} = \liecpt$. The operator $Q$ is then defined at $\psi \in W^{l,2}(E)$ by letting $h$ be the unique orthogonal projection of $\psi$ to $\liecpt \subset W^{l,2}(E)$ and letting $\phi$ be the unique element in $W^{2,l+2}(E)$ that is orthogonal to $\liecpt$ and such that $\widehat{\m{L}}(\phi) = \psi-h$.
The operator norm of $Q$ is then the reciprocal of the largest $C$ for which Equation \eqref{eq:mLbound} holds.
Moreover, our choice of the right inverse $Q$ is uniquely determined by the uniqueness of such $h$ and $\phi$.

\subsection{Linear theory after perturbations} 
The aim of this section is to extend Proposition \ref{prop:linbounds} uniformly in the Kuranishi family $V_\pi$ and in $\Omega^{1,1}(B)$. 
To do this, for each $y \in V_{\pi}$ and K\"ahler form $\beta \in \Omega^{1,1}(B)$, we need to consider the family of operators $P_{y, \beta}$ as in Proposition \ref{prop:linbounds}, varying smoothly with $y$, where $P_{y, \beta}(\phi,0)$ is the linearisation of the OSC equation. Thus in particular we will consider the family of operators $\widehat{\m{L}}_{y, \beta}$.
We prove the following bound.
\begin{proposition}
\label{prop:linboundsfam}
There exists open neighbourhoods $V'_{\pi} \subset V_{\pi}$  of the origin and $W \subset \Omega^{1,1}(B)$ of $\omega_B$, and a constant $C>0$ such that for all $(y, \beta) \in V'_{\pi} \times W$, the operator $P_{y,\beta} : W^{l+2,2}(E) \times \liecpt \to W^{l,2}(E)$ admits a right inverse $Q_{y,\beta} : W^{l,2}(E) \to W^{l+2,2}(E) \times \liecpt$ satisfying 
$$
\| Q_{y, \beta} \| \leq C.
$$
\end{proposition}

\subsubsection{The unobstructed case}
We first give the proof in the case where $V_\pi$ consists solely of integrable deformations. This is the case, for example, when the cohomology $H^2(X, \m{V}^{1,0})$ is trivial and the deformations are unobstructed.
\begin{proof}[Proof of Proposition \ref{prop:linboundsfam}: the unobstructed case]
Proposition \ref{prop:linbounds} gives the result for the operator $P_{0, \omega_B}$. It therefore suffices to show that there exists a constant $c>0$, that does not depend on $y$ or $\beta$, such that 
\begin{align}\label{eq:changeinP}
\|P_{y,\beta}-P_{0,\omega_B}\|_{W^{l+2,2}(E) \times \liecpt} \leq c(\|y\| + \| \beta - \omega_B\|)
\end{align}
for all $y$ sufficiently close to the origin in $V_{\pi}$ and $\beta$ sufficiently close to $\omega_B$ in $\Omega^{1,1}(B)$, which is a similar bound to that of Lemma \ref{lem:changeinoscoperator}, only for the linearised operator. Note that the norm used on $W^{l+2,2}(E)$ depends on $(y, \beta)$, but that these are uniformly equivalent for all $(y, \beta)$ sufficiently close to $(0, \omega_B)$. 

As the $\liecpt$-component in the expression of $P_{y,\beta}$ does not change with $(y, \beta)$, we only need to establish this bound for the linearisation of the OSC operator. We first note that the operator $\widehat{\m{L}}_{y, \beta}$ is the linearisation of the \osc operator $OSC(\omega, \beta, y)$ only at a solution to the equation. In general, there is an additional term arising from the expansion of the term
$$
\langle \nabla S(\omega_k), \nabla \phi \rangle_{\omega_k}
$$
in the linearisation of the scalar curvature. However, as $X \to B$ is fibrewise cscK and the fibration $Y \to B$ when $y=0$ and $\beta=\omega_B$ admits a solution to the OSC equation, the projection to $C^{\infty}(E)$ of the $O(k^{-1})$-term of this expansion is bounded above by a constant multiple of $\|y\| + \| \beta - \omega_B\|$. Thus, it suffices to establish the bound \eqref{eq:changeinP} for the $\widehat{\m{L}}_{y, \beta}$.

The above bound will in turn follow from analogous bounds for the operators $\m{R}=\m{R}_{y,\beta}$ and $\m{A}=\m{A}_{y,\beta}$ in Equations \eqref{Eq:operator_R} and \eqref{Eq:operator_mA}. Indeed, the actual operator is $\m{R}^* \m{R} + \m{A}^*\m{A}$, where the adjoint is now computed with respect to the metric induced by $\omega_F + \beta$ and the complex structure associated to $y \in V_{\pi}$. This metric differs from that of the metric induced by $\omega_F + \omega_B$ and the original complex structure by an operator which is $O(\|y\| + \| \beta - \omega_B\|)$. It follows that the adjoints differ by an $O(\|y\| + \| \beta - \omega_B\|)$ operator, too, provided $\|y\| + \| \beta - \omega_B\|$ is sufficiently small.

We first consider the dependence of $\m{R}(\varphi) =  \delbar_B \nabla_{\Ver}^{1,0} \varphi$ on $y$ and $\beta$. The operator $\delbar_B$ is independent of $y$ and $\beta$ as it only depends on the complex structure on $B$. The operator $\nabla_{\Ver}^{1,0}$ is independent of $\beta$ and depends on $y$ in both the application of the vertical gradient and in taking its $(1,0)$-part. The latter depends continuously on $y$ and is $O(\| y\|)$. The former involves the inverse of the metric induced by the complex structure associated to $y$. As the metric varies in an $O(\|y\|)$-fashion, so does its inverse and hence the gradient, provided $\|y\|$ is sufficiently small. In conclusion, $\m{R}_{y, \beta} - \m{R}_{0,\omega_B}$ is $O(\|y\|)$ for all $y$ sufficiently close to the origin, which gives the required bound on the $\m{R}$-part.

Finally, we consider $\m{A}(\varphi) = \dd_0\Phi\left(A_{\varphi} v\right)$. The operator does not depend on the base metric, and the dependence on $y$ is in $\Phi$ and $v$. Now, $\Phi$ is the relative Kuranishi map in Theorem \ref{Thm:relative_Kuranishi}, which is a smooth map, and hence its change is $O(\| y\|)$. Finally, in the discussion of the dependence of $\Theta_2$ on the parameters, leading to Lemma \ref{lem:changeinoscoperator}, we saw that $v=v_y$ depends continuously on $y$. Thus, $\m{A}_{y, \beta} - \m{A}_{0,\omega_B}$ is $O(\|y\|)$ for all sufficiently small $y$ as well, which concludes the proof.
\end{proof}

\subsubsection{The obstructed case and the extension to almost complex structures}
We now explain how to adapt the proof of Proposition \ref{prop:linboundsfam} to the case of non-integrable deformations.
The first step is to extend the operator $\widehat{\m{L}}_{y, \beta}$ to $y$ in $V_\pi$ outside of $V_\pi^+$, which in general may include non-integrable complex structures.
We stress that we are not interested in the geometric properties of such an operator outside of $V_\pi^+$, merely in its analytic properties.

The linearisation operator $\widehat{\m{L}}$ for the optimal symplectic connection operator is the sum \eqref{Eq:operator_L} of the terms $\m{R}^*\m{R}$ and $\m{A}^*\m{A}$.
We extend the two terms separately to operators on $V_\pi$.
For $y \in V_\pi$, let $x \in V_\pi$ be the point corresponding to the degeneration of $y$ given by the vector $v$, which we have extended to $V_\pi$ in \S \ref{subsec:extension_v}.

The operator $\m{R}^*\m{R}$ can be described as the composition of the projection $p_E$ with the $O(k^{-1})$-term in the adiabatic expansion of the linearisation of the scalar curvature.
For non-integrable complex structures we then use this interpretation, with the \emph{Chern} scalar curvature instead of the K\"ahler scalar curvature.
Let $g_{k,x} = g(\omega_k, J_x)$ be the Riemannian metric associated to $\omega_k$ and $J_x$, for $x \in V_{\pi}$ representing the relatively cscK degeneration of $y$. The linearisation of its Chern scalar curvature at $\varphi$ is given by the following operator, see e.g.\ \cite[Proposition 3.6]{AngellaPediconi_ChernScal},
\[
\begin{split}
D\Scal_{k,x} \vert_{(0,0)} (\varphi) = &-\Delta_{g_{k,x}}^2 (\varphi) - \langle \mrm{Ric}_{k,x}, (\dd\dd^c\varphi)^{1,1} \rangle_{g_{k,x}} \\
&+ \Delta_{g_{k,x}} \left(-\langle \dd\varphi, \vartheta_x \rangle_{g_{k,x}} + \mrm{Tr}_{g_{k,x}}\left(\frac{1}{2}\dd\varphi \circ N_x\right)\right) + \langle \mrm{Ric}_{k,x},\frac{1}{2}\dd\varphi\circ N_x\rangle_{g_{k,x}} \\
&+ \langle \dd (-\Delta_{g_{k,x}}\varphi +  \langle\dd\varphi, \vartheta_x \rangle_{g_{k,x}}) + \dd \mrm{Tr}_{g_{k,x}} \left(\frac{1}{2}\dd\varphi \circ N_x\right), \vartheta_x \rangle_{g_{k,x}},
\end{split}
\]
where
\begin{enumerate}
\item $\dd\dd^c = -\dd J_x  \dd$ and the $(1,1)$ part is taken with respect to $J_x$. In particular, when $J_x$ is integrable, then $(\dd\dd^c\varphi)^{1,1} = i\del\delbar\varphi$.
\item $\vartheta_x$ is the torsion 1-form, which is defined as $\vartheta_x(v) = \Lambda_{\omega_k} (\dd\omega_k)(v)$, for a vector field $v$. In general it satisfies that $\vartheta_x = O\left(\|x\|\right)$. In our case, however, since $\omega_k$ is globally closed, $\vartheta_x = 0$.
\item $N_x$ is the Nijenhuis tensor, which satisfies that $N_x = O\left(\|x\|^2\right)$. Note that there is no dependency on $k$ in the Nijenhuis tensor because it only depends on the complex structure $J_x$.
\end{enumerate}
The last two parts follow because $J_0$ is integrable.
Outside of the integrable locus, we define the extension of $\m{R}^*\m{R}$ to be the $C^\infty(E)$-term of the subleading-order term in $k$ of $D\Scal_{k,x} \vert_{(0,0)}$.

We now turn our attention to the operator $\m{A}^*\m{A}$.
By definition \eqref{Eq:operator_mA}, we have that
$\m{A}(\varphi) = \dd_0\Phi\left(A_{\varphi} v\right)$ for every $\varphi \in C^\infty(E)$, and, on the fibre $Y_b$,
\[
(A_\varphi v)\vert_b := -(\m{L}_{\mrm{grad}^\omega \varphi} \mbf{v}_b)\vert_0,
\]
where $v$ is the vector field associated to $y \in V_\pi$ defined in  \S \ref{subsec:extension_v}. Thus, the definition of $\m{A}$ makes sense for $y$ outside of $V_\pi^+$.
Moreover, the adjoint operator is defined with respect to the Riemannian metric $g_x = g(\omega_F + \omega_B, J_x)$ at the degeneration point.

\begin{proof}[Proof of Proposition \ref{prop:linboundsfam}: the general case]\todo{check the proof}
We follow the same strategy as in the unobstructed case and want to show there is a constant $c>0$, independent of $y$ and $\beta$, such that 
$$
\|P_{y,\beta}-P_{0,\omega_B}\|_{W^{l+2,2}(E) \times \liecpt} \leq c(\|y\| + \| \beta - \omega_B\|).
$$
As before, we immediately reduce to this statement for the operators $\widehat{\m{L}}_{y, \beta}$.

We begin with the extension of the operator $\m{R}^*\m{R}$, which is the $O(k^{-1})$-term of the linearisation $D\Scal_{k,x} \vert_{(0,0)} (\varphi)$ of the Chern scalar curvature written above, which becomes
 \begin{equation}\label{eq:lin_scal_nonint}
\begin{split}
D\Scal_{k,x} \vert_{(0,0)} (\varphi) = &-\Delta_{g_{k,x}}^2 (\varphi) - \langle \mrm{Ric}_{k,x}, (\dd\dd^c\varphi)^{1,1} \rangle_{g_{k,x}} \\
&+ \Delta_{g_{k,x}} \left(\mrm{Tr}_{g_{k,x}}\left(\frac{1}{2}\dd\varphi \circ N_x\right)\right) + \langle \mrm{Ric}_{k,x},\frac{1}{2}\dd\varphi\circ N_x\rangle_{g_{k,x}},
\end{split}
\end{equation}
since the torsion vanishes.

 Note first that if $y \in V_{\pi}$ and $x$ is the corresponding limit point, the map $y \to x$ is continuous and so we have a bound $|x| \leq C |y|$ for all $y$ sufficiently close to the origin. So a bound in terms of the norm of $x$ will yield the required bound in terms of $y$. We will now argue that each of the $O(k^{-1})$-terms in the expansion of the linearisation \eqref{eq:lin_scal_nonint} varies continuously with $x$. 

We begin with the Laplacian $\Delta_{g_{k,x}}(\varphi) = \Lambda_{\omega_k, x} \left( dd_x^c \varphi\right)$, where $\Lambda_{\omega_k, x}$ is the contraction with respect to $(\omega_k,J_x)$ and $d^c_x = J_x d J_x$. As the $J_x$ vary continuously in $C^{l,\alpha}$ for any $l,\alpha$, we have that $d^c_x - d^c_0$ is an $O(|x|)$-operator. Moreover, for a $2$-form $\alpha$, we can use the expression 
\begin{equation}\label{eq:contraction_2form}
\Lambda_{\omega_{k, x}}(\alpha) \omega_k^{m+n} = (m+n) \alpha \wedge \omega_k^{m+n-1}
\end{equation}
to see that we can write 
$$
\Lambda_{\omega_{k, x}}(\alpha) = \Lambda^0_{x, \beta} (\alpha) + k^{-1} \Lambda^1_{x, \beta}(\alpha) + O(k^{-2})
$$
where in fact $\Lambda^0_{x, \beta}$ is independent of $\beta$, and that for each $j$ there is a $c>0$ such that 
$$
\| \Lambda^j_{x, \beta}(\alpha) - \Lambda^j_{0, \omega_B}(\alpha) \| \leq c \cdot \|x\| \cdot \|\beta -\omega_B\|  \cdot \| \alpha \|.
$$
Thus, we see that we have an expansion
$$
\Delta_{g_{k,x}}(\varphi) = \Theta^0_{x, \beta} (\varphi) + k^{-1} \Theta^{1}_{x, \beta} (\varphi) + O(k^{-2})
$$
of the Laplacian. This is uniform in $x$ and $\beta$ and the operators $\Theta^j_{x, \beta}$ differ by the central operator $\Theta^j_{0, \omega_B}$ by a term which is $O(\|x\| + \|\beta - \omega_B\|)$. 

These bounds are as operators $ \Theta^{j,l}_{x, \beta} : W^{l+2,2} \to W^{l,2}$, for any given $l$. As an operator $W^{l+4,2} \to W^{l,2}$, the $O(k^{-1})$-term in the expansion of the squared Laplacian $\Delta_{g_{k,x}}^2 (\varphi)$ is given by
$$
\varphi \mapsto (\Theta^{0,l}_{x, \beta} \circ \Theta^{1,l+2}_{x, \beta} + \Theta^{1,l}_{x, \beta} \circ \Theta^{0,l+2}_{x, \beta}) (\varphi).
$$
It follows that this varies as $O(\|x\| + \|\beta - \omega_B\|)$ as well, which shows the required bound for the first of the four terms in the expression of $D\Scal_{k,x} \vert_{(0,0)} (\varphi)$.

Next, we consider the term $\langle \mrm{Ric}_{k,x}, (\dd\dd^c\varphi)^{1,1} \rangle_{g_{k,x}}$. As above, $(\dd\dd^c\varphi)^{1,1}$ varies continuously with $x$. Next, we consider the Ricci curvature, and we argue as in \cite[Lemma 3.3]{fine04} (see also \cite[Lemma 4.6]{dervansektnan19b}). Using the isomorphism
$$
\Lambda^{m+n}TX \cong \Lambda^m \cV \otimes \pi^* \Lambda^n TB
$$ 
one sees that $\mrm{Ric}_{k,x}$ is the sum of the curvature $\rho_{x,\beta,k}$ on $\Lambda^m \cV$ and $i F_{x,\beta,k}^{\Lambda^n H}$ on $\pi^* \Lambda^n TB$. The former depends only on the vertical part of the K\"ahler metric, so $\rho_{x,\beta,k} = \rho_x$ is independent of $k$ and $\beta$, and varies continuously with the vertical metric. Thus, $\rho_x - \rho_0$ is $O(\|x\|)$. For the horizontal term, another metric on $\pi^* \Lambda^n TB$ is the one induced by $\beta$, whose curvature is $\mrm{Ric}(\beta)$. Comparing $i F_{x,\beta,k}^{\Lambda^n H}$ to $\mrm{Ric}(\beta)$, one sees as in  \cite[Lemma 3.3]{fine04} and \cite[Lemma 4.6]{dervansektnan19b} that $i F_{x,\beta,k}^{\Lambda^n H}$ admits an expansion
$$
i F_{x,\beta,k}^{\Lambda^n H} = \mrm{Ric}(\beta) + k^{-1} F^1_{x,\beta} + O(k^{-2}).
$$
Moreover, there is a $c>0$ such that
$$
\| \mrm{Ric}(\beta) - \mrm{Ric}(\omega_B) \| \leq c \|\beta - \omega_B\|
$$
and
$$
\| F^1_{x,\beta} -  F^1_{0,\beta} \| \leq c \|x\| \|\beta - \omega_B\|.
$$
Finally, we consider the metric $g_{k,x}$ on $2$-forms. Let $\alpha, \beta$ be $2$-forms. Then
\[
\langle \alpha, \beta \rangle_{g_{k,x}} = \langle \alpha^V, \beta^V\rangle_{g_x^V} + k^{-1}  \langle \alpha^{mix}, \beta^{mix} \rangle_{g_x^V, g_\beta^H}  + \Ok{-2},
\]
where the indices $V$, $H$ and $mix$ denote the vertical, horizontal and mixed components of the $2$-forms. In particular, the $\Ok{-1}$-term contains the mixed components, and it varies in a $O(\|x\| + \|\beta-\omega_B\|)$ way. 
Thus, the subleading-order term in the second term in \eqref{eq:lin_scal_nonint} varies in a $O(\|x\|^2 + \|\beta-\omega_B\|^2)$ way.

We now look at the third term in \eqref{eq:lin_scal_nonint}. In the expression
\[
\mrm{Tr}_{g_{k,x}}\left(\frac{1}{2}\dd\varphi \circ N_x\right)
\]
the term $\dd\varphi \circ N_x$ is a $2$-form: with $\mrm{Tr}_{g_{k,x}}$ we denote the operation of raising an index using the metric $g_{k,x}$, thus obtaining an endomorphism of $TX$, and then taking the trace of such an endomorphism.
Hence, analogously to the expansion \eqref{eq:contraction_2form}, we get that for an endomorphism $\phi$ of $TX$,
\[
\mrm{Tr}_{g_{k,x}}(\phi) = \mrm{Tr}^0_{x, \beta}(\phi) + k^{-1} \mrm{Tr}^1_{x, \beta}(\phi) + \Ok{-2},
\]
where $\mrm{Tr}^0_{x, \beta}(\phi)$ is independent of $\beta$.
Thus there exists a constant $C$ such that
\[
\| \Tr^j_{x, \beta}(\phi)- \Tr^j_{0, \omega_B}(\phi) \| \le C \|\beta -\omega_B\| \|x\| \|\phi\|.
\]
When we take $\phi= \dd\varphi \circ N_x$, we have that the third term varies in a $O(\|x\|^3 + \|\beta - \omega_B\|)$, since $N_x= O(\|x\|^2)$.

It remains to bound the final term in \eqref{eq:lin_scal_nonint}.
This is similar to the second term, save for the fact that we now have a further dependence on $x$ in the Nijenhuis tensor.
Thus the subleading-order term varies in a $O(\|x\|^3 + \|\beta - \omega_B\|^2)$ way.

Finally, we establish a similar bound for the operator $\m{A}^*\m{A}$. Exactly as in the proof in the unobstructed case, it follows that the adjoints differ by an operator which is $O(\|y\| + \| \beta - \omega_B\|)$, provided $\|y\| + \| \beta - \omega_B\|$ is sufficiently small. Thus we want to show that 
$$
\|\m{A}_{y,\beta} - \m{A}_{0, \omega_B}\| = O(\|y\|)
$$
where $\m{A}$ is the operator associated to the initial degeneration to a fibrewise cscK fibration. 
This follows exactly as in the unobstructed case, since, as noted above, the definition of $\m{A}$ makes sense for $y$ outside of $V_\pi^+$ and $v_y$ depends continuously on $y$.
\end{proof}

\section{Perturbation of the base metric and stability}\label{sec:perturbations}

In this section, we describe how the OSC equation behaves when we perturb the base metric, locally in the finite-dimensional Kuranishi space, and we relate the existence of optimal symplectic connections to stability of fibrations around a solution.

\subsection{The Dervan--Hallam formalism and the Weil--Petersson metric}
In this section, we describe how the OSC equation can be viewed as a moment map equation on $V_\pi^+$: the group $\cpxgp$ acts on $V_\pi$ and it preserves $V_\pi^+$ \cite[Lemma 4.3]{Ortu_OSCmomentmap}, and we want to interpret the OSC equation as a moment map equation for the action of this group.
Here we adopt the formalism of Dervan--Hallam \cite{DervanHallam23} for moment maps, adapted to the fibration setting in \cite{Ortu_OSCmomentmap}: we interpret the deformations of the fibration $Y \to B$ as a universal family $\m{U} \to B\times V_\pi$, where $\m{U}_0 = Y \to B$ admits an optimal symplectic connection.
The fibres of $\m{U} \to V_\pi$ are diffeomorphic to $M$, where $M$ is the underlying smooth manifold to the total space $Y$.
Let $\widehat{\omega}_{k}$ be a relatively (almost)-K\"ahler metric on $\m{U}$ obtained pulling back the metric $\omega_k$ from $Y$.
Then
\[
\widehat{\omega}_{k} =\widehat{\omega}+k\omega_B,
\]
where $\widehat{\omega}$ is the pullback of $\omega$ from $Y$.
The group $\cptgp$, defined in \eqref{eq:cptgp}, acts on $\m{U}$ so that the family $\m{U}\to B \times V_\pi$ is $\cptgp$-equivariant, where the action is trivial on $B$.
We then have a symplectic form on $V_\pi$, defined as follows: given two tangent vectors $\alpha_1, \alpha_2$ at a point $y \in  V_\pi$, the differential of the Kuranishi map \ref{Eq:rel_Kuranishi_map} is an injective map
\[
\dd_y\Phi : T_yV_\pi \hookrightarrow \widetilde{H}^1_{\Ver}
\]
inside a space of $(0,1)$-forms with values in the $(1,0)$-vertical tangent bundle of $X \to B$.
Then the Hermitian metric $\omega_F+\omega_B$ induces a Hermitian metric on $T_yV_\pi$ whose imaginary part is given by:
\begin{equation}\label{Eq:WP_metric}
\langle \alpha_1,\alpha_2\rangle_{\omega_{F}+\omega_B} = \int_{X} \Lambda_{\omega_{F}+\omega_B}\mrm{Tr}_{\omega_{F}} (\alpha_1\overline{\alpha_2}) \omega^m\wedge\omega_B^n.
\end{equation}

\begin{proposition}[{\cite[Theorem 4.7]{Ortu_OSCmoduli}}]
The $2$-form $\Omega$ given by
\[
\Omega_y (\alpha_1, \alpha_2) = \langle J_y\alpha_1, \alpha_2\rangle_{\omega_F+\omega_B},
\]
where $J_y = \Phi(y)$, is a K\"ahler form on $V_\pi$.
\end{proposition}
We call $\Omega$ the \emph{Weil--Petersson} metric on $V_\pi$.
In \cite{{Ortu_OSCmoduli}}, the first-named author defined $\Omega$ on $V_\pi^+$. Here we consider it on the whole $V_\pi$, since the definition \eqref{Eq:WP_metric} does not depend on the specific structure of $V_\pi^+$.
The following result provides a fibre-integral formula for the Weil--Petersson metric in $V_\pi^+$.

\begin{lemma}[{\cite[Lemma 4.5]{Ortu_OSCmoduli}}]\label{Lemma:fibre_integral}
The Weil--Petersson metric $\Omega$ \eqref{Eq:WP_metric} can be written as the fibre integral
\begin{equation}\label{Eq:fibre_integral}
\Omega=I_0 +I_1+I_2 + I_3,
\end{equation}
where
\begin{align}
&I_0=-\int_{\m{U}/V_\pi} i\del\delbar \log \det(\widehat{\omega})\wedge\widehat{\omega}^{m}\wedge\omega_B^{n} + \frac{1}{n+m+1}\int_{\m{U}/V_\pi} \widehat{S}_b \widehat{\omega}^{m+1}\wedge\omega_B^{n}, \\
&I_1 =  \frac{1}{n+m+1}\int_{\m{U}/V_\pi} \widehat{S}_b \widehat{\omega}^{m+2}\wedge\omega_B^{n-1}, \notag \\
&I_2 = - \frac{1}{n}\int_{\m{U}/V_\pi} \mrm{Scal}(\omega_B)\widehat{\omega}^{m+1}\wedge\omega_B^n, \notag \\
&I_3 =  \frac{1}{n+m+1}\int_{\m{U}/V_\pi} \left(\mrm{Scal}(\omega_B)- \Lambda_{\omega_B}\widehat{\alpha}\right)  \widehat{\omega}^{m+1}\wedge\omega_B^n. \notag
\end{align}
\end{lemma}
In the statement, $\widehat{\alpha}$ is a closed two-form on $B$ obtained as the subleading-order term by expanding the vertical scalar curvature of $\widehat{\omega}_k$ in powers of $k$.

As a consequence of \cite[Theorem 4.6]{DervanHallam23}, we obtain the following interpretation of the optimal symplectic connection operator as a moment map.
\begin{theorem}[{\cite[Theorem 4.5]{Ortu_OSCmomentmap}}]\label{Thm:osc_momentmap}
Let $\tau$ be a moment map for the action of $\cptgp$ on $\m{U}$ with respect to the relatively symplectic form $\widehat{\omega}_k$.
The map $\theta$ defined as
\begin{equation}\label{Eq:osc_momentmap}
\langle \theta(y), v \rangle = \int_{\m{U}_y} \langle \tau, v \rangle\vert_y OSC(\omega,y) \omega_y^m\wedge \omega_B^n
\end{equation}
is a moment map on $V_\pi^+$ for the action of $\cptgp$ with respect of the Weil--Petersson metric $\Omega $.
\end{theorem}

\subsection{Perturbation of the base metric}\label{subsec:pertbasemetric}
We now perturb $\omega_B$ by adding $\varepsilon\beta$, for $|\varepsilon| \ll 1$ and $\beta$ a closed $(1,1)$-form on $B$.
Thus we perturb $\omega_k$ to
\[
\omega_{k,\varepsilon} = \omega + k(\omega_B + \varepsilon \beta).
\]
This perturbation induces a perturbation of the \osc operator $OSC(\omega,y)$ to 
\[
OSC_\varepsilon(\omega,y) = p_E\left( \Delta_{\Ver}(\Lambda_{\omega_B + \varepsilon \beta} (\gamma^*F_{\m{H}}))+ \Lambda_{\omega_B+\varepsilon\beta}\rho_{\m{H}}\right) + \frac{1}{2}\nu_{x_y}(v_y)
\]
for $y \in V_\pi^+$.
The goal of this section is to interpret optimal symplectic connections for the perturbed metric as zeroes of a finite-dimensional moment map on $V_\pi^+$.
For this, we solve a more general equation than the OSC equation for \emph{every} $y \in V_\pi^+$. This is easier analytically than trying to solve the OSC equation directly, but only ensures that the OSC operator lands in a finite-dimensional obstruction space. In the next section, we will relate the vanishing of this obstruction to fibration stability and use the moment map flow to obtain a genuine solution. 

The obstruction space can be understood in the following way. Until now, we have interpreted $\liecpt$ as the space of fibrewise holomorphy potentials with respect to the fibrewise metric $(\omega, I)$ which preserve the deformation $v$. This means that we have identified $\sigma \in \liecpt$ with the corresponding $h(\sigma) \in C^\infty(E)$, which is the holomorphy potential of average $0$ with respect to $\omega$ on each fibre. Note that when changing $(\omega, I)$ to $(\omega + i\del\delbar\phi, I)$, the corresponding function changes to
\begin{align}
\label{eq:changedpot}
h_\phi(\sigma) = h(\sigma) + \langle \sigma , \nabla_{\omega} \phi \rangle_{\omega}.
\end{align}

Let us now take one step forward and consider a different complex structure $J_y$ instead of the central complex structure $I$.
If $\phi$ is a function on $Y_y = (M, J_y)$, we will call the corresponding $h_{\phi}(\sigma)$ obtained using Equation \eqref{eq:changedpot} an \emph{obstruction potential} for the relatively K\"ahler metric $(\omega + i\del\delbar\phi, J_y)$, where we use the complex structure $J_y$ to compute $i\del\delbar\phi$. We let the space of all such potentials be denoted $\mathfrak{k}_{y, \phi}$. The more general equation that we solve is that the OSC operator at $y$ equals $h_{\phi_y}(\sigma_y)$ for some $\phi_y$ and $\sigma_y$ (both depending on $y$), which means that the image of the OSC operator lies $\mathfrak{k}_{y, \phi_y}$.
Note that at the central complex structure $I$ all such functions are global holomorphy potentials, and so here we are solving the extremal OSC equation. However, for other complex structures $J_y$ the functions in $\mathfrak{k}_{y, \phi_y}$ only have such an interpretation when $\sigma$ is a holomorphic vector field with respect to $J_y$, hence the terminology \emph{obstruction} potentials. 

We prove the following.

\begin{theorem}\label{thm:approx_sol}
After potentialy shrinking $V_{\pi}$ we have that for every $y \in V_\pi$ and for all sufficiently small $\varepsilon$, there exists a $\phi_{y,\varepsilon} \in C^\infty(M)$ such that 
\[
OSC_{\varepsilon}(\omega+i\del\delbar\phi_{y,\varepsilon}, J_y) \in \mathfrak{k}_{y, \phi_{y,\varepsilon}},
\]
i.e.\ $OSC_{\varepsilon}(\omega+i\del\delbar\phi_{y,\varepsilon}, J_y)$ is an obstruction potential for $(\omega+i\del\delbar\phi_{y,\varepsilon}, J_y)$.
\end{theorem}

To prove Theorem \ref{thm:approx_sol}, we use the following quantitative implicit function theorem.
\begin{theorem}[{\cite[Theorem 25]{bronnle15}}]
\label{thm:IFT}
Suppose $F : \cB_1 \to \cB_2$ is a differentiable map of Banach spaces whose derivative at $x_0$ is surjective with right inverse $Q$. Let
\begin{itemize}
\item $\delta'$ denote the radius of a ball in $\cB_1$ such that $F - D_{x_0}F$ is Lipshitz with constant $\frac{1}{2\norm{Q}}$;
\item $\delta = \frac{\delta'}{2 \norm{Q}}$.
\end{itemize}
Then for all $z \in \cB_2$ such that $\| z - F(x_0) \|_{\cB_2} < \delta$ there exists an $x \in \cB_1$ with $\| x - x_0 \|_{\cB_1} < \delta'$ such that $F(x) = z.$
\end{theorem}

\begin{proof}[Proof of Theorem \ref{thm:approx_sol}]
We apply Theorem \ref{thm:IFT} to the Sobolev spaces $\cB_1 = W^{l+2,2} \times \liecpt$ and $\cB_2 = W^{l,2}$ with respect to the norm induced by the volume form $\omega^n \wedge (\omega_B + \varepsilon\beta)^m$. Let
\begin{align}
F_{y, \varepsilon} : W^{l+2,2} \times \liecpt &\to W^{l,2} \\
(\phi, \sigma) &\mapsto OSC_\varepsilon(\omega+i\del\delbar\phi,y) - h_\phi(\sigma),
\end{align}
where $h_\phi(\sigma)$ is the obstruction potential of $\sigma$ with respect to the fibrewise metric $\omega + i\del\delbar\phi$ given as in Equation \eqref{eq:changedpot}.
Let $\varepsilon$ be sufficiently small so that Proposition \ref{prop:linboundsfam} applies to $\omega_B + \varepsilon\beta$.
In particular, we know that, for a sufficiently small $\varepsilon$, the linearisation $P_{y, \varepsilon}$ of $F_{y, \varepsilon}$ at $x_0 = (0, \sigma_{y,\varepsilon})$ admits a right inverse $Q_{y, \varepsilon}$ such that
\[
\norm{Q_{y, \varepsilon}} \le C
\]
for some constant $C>0$. So we have that
\[
\frac{1}{2\norm{Q_{y, \varepsilon}}} > C_1,
\]
with $C_1 >0$.
From the Mean Value Theorem, we have that $F_{y,\varepsilon}- P_{y, \varepsilon}$ is Lipschitz with constant $C_2r$ on a ball of radius $r$ about the origin in $\m{B}_1$.
Therefore, in a ball of radius $\delta' = \frac{C_1}{C_2}$ in $\m{B}_1$, we have that $F_{y,\varepsilon}- P_{y, \varepsilon}$ is Lipschitz with constant $\frac{1}{2\norm{Q_{y, \varepsilon}}}$.

Let $\delta_\varepsilon = \frac{\delta'}{2\norm{Q_{y, \varepsilon}}}$. Then $\delta_\varepsilon$ is bounded below by a constant $C_3$, uniformly in $\varepsilon$.
Hence, Theorem \ref{thm:IFT} applies.
\end{proof}

The $\phi_{y,\varepsilon}$ depend smoothly on $y$ and hence glue to a function $\phi_\varepsilon$ on the total space of the universal family over $V_{\pi}$. For each $y$, we let $\omega_\varepsilon = \omega+i\del\delbar\phi_{y,\varepsilon}$.
Thus, from here on, we rename $\omega_{k,\varepsilon}$ to
\[
\omega_{k,\varepsilon} = \omega_\varepsilon + k (\omega_B + \varepsilon \beta),
\]
and we consider the optimal symplectic connection operator $OSC_\varepsilon(\omega_\varepsilon, y)$.

Now, the metric $\omega_{k,\varepsilon}$ induces an $\varepsilon$-dependent family of metrics
\[
\widehat{\omega}_{k, \varepsilon} = \widehat{\omega}_\varepsilon+k(\omega_B + \varepsilon \beta)
\]
on the universal family, which in turn can be used to define a family of Weil--Petersson metrics $\Omega_{\varepsilon}$ using the fibre integral formula \eqref{Eq:fibre_integral}.
Such a family is well defined on the integrable locus of $V_\pi$, since the fibre integral formula gives a closed $2$-form.

\begin{lemma}
The Weil--Petersson metrics $\Omega_\varepsilon$ can be extended to a K\"ahler form on $V_\pi$.
\end{lemma}
\begin{proof}
The fibre integral expression \eqref{Eq:fibre_integral} of the Weil--Petersson metric $\Omega$ is obtained from the adiabatic expansion of the fibre-integral formula of the Weil--Petersson metric considered by Dervan--Hallam for the scalar curvature:
\begin{equation}\label{Eq:WPmetric_scal}
\Omega_{k} =  \frac{\widehat{S}}{n+1}\int_{\m{U}/V}\widehat{\omega}_k^{n+1} - \int_{\m{U}/V} \rho_k \wedge \widehat{\omega}_k^n,
\end{equation}
where $V$ is the Kuranishi space of $X$, without considering the fibration structure, and $\rho_k$ is the relative Ricci curvature of $\widehat{\omega}_k$.
Likewise, on the integrable locus the $2$-form $\Omega_\varepsilon$ is obtained by expanding in $k$ the $2$-form $\Omega_{k,\varepsilon}$, defined as in \eqref{Eq:WPmetric_scal} where we use $\widehat{\omega}_{k,\varepsilon}$ in place of $\widehat{\omega}_k$.
Outside of the integrable locus, it follows from \cite[Proposition 2.13]{Ortu_OSCmomentmap} and \cite[Proposition 4.2]{DervanNaumann_ModuliCscK} that there exists a smooth function $f_{k,\varepsilon}:V_\pi \to \bb{R}$ defined as
\[
f_{k,\varepsilon}(y) = \int_{0}^{1}\int_{\m{U}_y} \phi_y \left(\Scal(\omega_{k, t\phi_{\varepsilon,y}}, \Phi(y))-\widehat{S}\right)\omega_{k, t\phi_{\varepsilon,y}}^n \dd t,
\]
where $(\omega_{t\varphi_{\varepsilon,y}}, \Phi(y)) =( \omega + \frac{1}{2}(\dd\dd^c(t\varphi_{\varepsilon,y}))^{1,1}, \Phi(y))$, such that
\begin{equation}\label{eq:ext_WP_metric_k}
\Omega_k-\Omega_{k, \varepsilon} = -i\del\delbar f_{k,\varepsilon}.
\end{equation}
By expanding \eqref{eq:ext_WP_metric_k} in powers of $k$, we obtain that there exists a function $f_\varepsilon$, which is $\cptgp$-invariant, such that
\[
\Omega-\Omega_\varepsilon = -i\del\delbar f_\varepsilon,
\]
which we use to extend $\Omega_\varepsilon$ to $V_\pi$.
\end{proof}

From Theorem \ref{Thm:osc_momentmap}, we know that there exists a moment map $\theta_\varepsilon: V_\pi^+ \to \mrm{Lie}(\cptgp)$ with respect to $\Omega_\varepsilon$ such that $\theta_\varepsilon (y)=0$ if and only if $OSC_\varepsilon(\omega,y)$ is $L^2(\omega_{k,\varepsilon})$-orthogonal to $\mrm{Lie}(\cptgp)$.
The following proposition allows us to interpret zeroes of the moment map as genuine solutions to the OSC equation.

\begin{proposition}\label{prop:zeromm}
A point $y \in V_\pi^+$ is a zero of the moment map $\theta_\varepsilon$ if and only if $(\omega_{k,\varepsilon}, \Phi(y))$ is an optimal symplectic connection.
\end{proposition}
\begin{proof}
The proof is identical to that of \cite[Lemma 4.15]{OrtuSektnan_vb}, which uses a projection argument.
In fact, Theorem \ref{thm:approx_sol} produces, for every $y \in V_\pi$, a function $\phi_{y,\varepsilon}$ such that $OSC_{\varepsilon}(\omega+i\del\delbar\phi_{y,\varepsilon}, y)$ belongs to the space $\mathfrak{k}_{y, \phi_{y,\varepsilon}}$ of obstruction potentials on \emph{each fibre} of the universal family $\m{U} \to V_\pi$.
We can then project this space to the space of holomorphy potentials on $\m{U}$ which belong to $\liecpt$, restricted to the fibres.
These two function spaces are both isomorphic to the Lie algebra $\liecpt$, but are different in general. However, as the two functions agree at the central fibration, one can argue using linear algebra that the projection is a perturbation of the identity and therefore an isomorphism. We leave it to the proof of \cite[Lemma 4.15]{OrtuSektnan_vb} for the details.
\end{proof}

\subsection{Stability and the moment map flow}
To construct an optimal symplectic connection on $(Y, H_Y) \to (B, L_\varepsilon)$ we use the flow associated with the sequence of moment maps $\theta_\varepsilon$, following \cite[\S4.2]{DervanMcCarthySektnan}, which builds on \cite{GeorgoulasRobbinSalamon_GITbook,ChenSun_CalabiFlow}.
For each $\varepsilon$, the moment map flow associated to the moment map $\theta_\varepsilon$ is given by 
\[
\begin{aligned}
&\frac{\dd}{\dd t} y_t = J \eta({\theta_\varepsilon(y_t)})\\
&y_{0} = y,
\end{aligned}
\]
where $\eta({\theta_\varepsilon(y_t)})$ is the infinitesimal vector field induced by $\theta_\varepsilon(y_t)$.
This is the gradient flow of the norm squared of the moment map \cite[Chapter 3]{GeorgoulasRobbinSalamon_GITbook}.
Up to shrinking $V_\pi^+$, since the origin of $V_\pi^+$ is in the closure of the orbit of $v$, for each $\varepsilon$ the moment map flow starting at a point $y$ converges to a unique point $y_{\varepsilon,\infty}$, which lies in $V_\pi^+$ since $V_\pi^+$ is locally closed \cite[\S4.2]{DervanMcCarthySektnan}.
Moreover, since $y$ represents an integrable complex structure and integrability is a closed condition, the limit point is also integrable.

The following results allow us to characterise the moment map flow. In the statements, we consider $\varepsilon$ as fixed.
The first result we need is a stability result for the flow, namely that the flow starting in $V_\pi^+$ remains in $V_\pi^+$.

\begin{proposition}\label{prop:stabilityflow}
 Assume that $\theta_\varepsilon(0)=0$. Then there exists a neighbourhood $N(0) \subset V_{\pi}^+$ such that for all $y \in N(0) \subset V_\pi^+$ the moment map flow starting at $y$ remains in $V_\pi^+$.
\end{proposition}
\begin{proof}
The Kuranishi space $V_\pi^+$ is a locally closed subvariety of $V_\pi$.
In Section \ref{subsec:pertbasemetric}, we have extended the moment map $\theta_\varepsilon$ and the K\"ahler form $\Omega_{WP}$ to $V_\pi$.
Thus, we can apply \cite[Proposition 2.4]{Ortu_OSCmomentmap} to $V_\pi$ and find that there exists a neighbourhood of the origin $U(0)$ in $V_\pi$ such that the flow starting in $U(0)$ stays in $V_\pi$.
Moreover, from Lemma \ref{Lemma:openness_setting} we know that $V_\pi^+$ is locally closed and is $V_\pi^+$ is $\cptgp$-invariant, so the flow starting in $U(0) \cap V_\pi^+$ stays in $V_\pi^+$.
\end{proof}
We can project the moment map orthogonally to a maximal torus $T$ in the Lie algebra of the stabiliser of $y$, so we obtain a moment map
\[
\theta_\varepsilon : V_\pi^+ \to \mf{k}_{T^\perp},
\]
where $ \mf{k}_{T^\perp} = \set{\xi \in \mf{k} \mid \langle \xi, h\rangle = 0 \ \text{for all}\ h \in \mf{t}}$ is the Lie algebra of a group $K_{T^\perp}$.
The following proposition follows from \cite[\S 2.1]{Ortu_OSCmomentmap} and the subsequent discussion, and \cite[Theorem 3.3]{GeorgoulasRobbinSalamon_GITbook}.
\begin{proposition}\label{prop:flowlimitpoint}
The limit point $y_\infty \in V$ of the moment map flow starting at $y$ belongs to the closure of the orbit $K_{T^\perp}^{\bb{C}} \cdot y$ and  $\mu_{T^\perp}(y_\infty)$ belongs to the Lie algebra $(\mf{k}_{T^\perp})_{y_\infty}$ of the stabiliser of $y_\infty$ under the action of $K_{T^\perp}$.
\end{proposition}

Thus, we can then always restrict ourselves to dealing with a discrete stabiliser. Finally, we have the following characterisation of the limit of the flow.
\begin{proposition}[{\cite[Corollary 4.14]{DervanMcCarthySektnan}}]\label{Prop:zero_in_orbit}
Let $\theta_\varepsilon$ be a sequence of moment maps on $V_\pi^+$ with respect to a sequence of K\"ahler forms $\Omega_{\varepsilon}$. Let $y \in V_\pi^+$ with finite stabiliser such that $y \in \overline{K^{\bb{C}}\cdot 0}$ and let $y_{\varepsilon,\infty}$ be the limit of the moment map flow starting at $x$. Then either one of the following happens:
\begin{enumerate}
\item\label{Item:inorbit} $\theta_\varepsilon(y_{\varepsilon,\infty}) = 0$ and $y_{\varepsilon,\infty} \in K^{\bb{C}}\cdot y$; 
\item\label{Item:notinorbit} $y_{\varepsilon,\infty} \notin K^{\bb{C}}\cdot x$ and there exists an element $\eta_\varepsilon \in \mf{k}$ and a point $\widetilde{y}_\varepsilon$ such that
\[
\lim_{t \to \infty} \exp(-it\eta_\varepsilon) \cdot y = \widetilde{y}_\varepsilon
\]
and $\langle \theta_\varepsilon (\widetilde{y}_\varepsilon), \eta_\varepsilon \rangle\ge 0$.
\end{enumerate}
\end{proposition}

We can now prove our main result.
\begin{theorem}\label{Thm:stability}
Let $(X, H_X) \to (B,L)$ be a fibration admitting a solution to the \osc equation. Let $(Y, H_Y) \to (B, L)$ be a deformation of $X \to B$ and let $y \in V_\pi^+$ be the corresponding point in the Kuranishi space. Then for every $|\varepsilon| \ll 1$ such that $(Y, H_Y) \to (B, L_\varepsilon)$ is fibration stable, there is $y_{\varepsilon,\infty} \in V_\pi^+$ in the $K^{\bb{C}}$-orbit of $y$ such that
\[
OSC_\varepsilon(\omega_\varepsilon,y_{\varepsilon,\infty}) = 0.
\]
\end{theorem}
\begin{proof}
Assume that $y$ has discrete stabiliser.
From Proposition \ref{prop:stabilityflow}, for every $\varepsilon$ the moment map flow of $\theta_\varepsilon$ starting at $y$ converges to a point $y_{\varepsilon,\infty}$ which belongs to $V_\pi$. 
Assume that $y_{\varepsilon,\infty} \notin \cptgp^{\bb{C}}\cdot y$. By Proposition \ref{Prop:zero_in_orbit} we can find $\xi_\varepsilon\ne 0$ in $ \liecpt$ and $\widetilde y_\varepsilon \in V_\pi$ such that
\begin{equation}\label{eq:theta_inner_product_positive}
\langle \theta_\varepsilon (\widetilde{y}_\varepsilon), \xi\rangle\ge 0.
\end{equation}

Let $f_\varepsilon$ be the fibrewise holomorphy potential induced by $\xi_\varepsilon$ and consider the expansion
\[
\langle \Scal(\omega_{k,\varepsilon}, \widetilde{y}_\varepsilon)-\widehat{S}, f_\varepsilon\rangle_k = \int_{M}( \Scal(\omega_{k,\varepsilon}, \widetilde{y}_\varepsilon)-\widehat{S})f \omega_{k,\varepsilon}^{n+m}.
\]
Expanding both the scalar curvature and the K\"ahler metric in powers of $k$ by plugging in the expansion of the volume and the expansion of the scalar curvature from Proposition \ref{prop:expansions}, we obtain that the leading-order term is, up to a constant,
\[
k^n \int_{M} (\widehat{S}_b - \widehat{S})f_\varepsilon \omega_\varepsilon^m\wedge\omega_{B,\varepsilon}^n
\]
and the subleading-order term is, up to a constant,
\begin{equation}\label{Eq:expansion_pairing_subleading}
k^{n-1} \int_M \theta_\varepsilon(\widetilde{y}_\varepsilon)f_\varepsilon\omega_\varepsilon^m\wedge\omega_{B,\varepsilon}^n + k^{n-1}\int_M (\widehat{S}_b - \widehat{S})f_\varepsilon \omega_\varepsilon^{m+1}\wedge\omega_{B,\varepsilon}^{n-1}.
\end{equation}
We know from \cite[Theorem 4.6]{DervanHallam23} that the scalar curvature is a moment map for the action of $K_{\pi}^+$ (in fact, for a larger group of biholomorphic isometries that contains $K_{\pi}^+$).
It follows from Theorem \ref{Thm:classical_Futaki_equal_DF} that the pairing
\[
\langle \Scal(\omega_{k,\varepsilon}, \widetilde{y}_\varepsilon)-\widehat{S}, f_\varepsilon\rangle_k
\]
is, up to a constant, equal to the opposite of the Donaldson--Futaki invariant of the test configuration for $Y_y$ generated by the infinitesimal vector field $\sigma_{f_\varepsilon}$ with central fibre $Y_{\widetilde{y}_\varepsilon}$.
Since $\xi_\varepsilon$ is in $\mf{k}_{\pi, v}$ the induced test configuration is in fact a fibration degeneration.
Comparing the expression \eqref{Eq:expansion_pairing_subleading} with the expansion of the Donaldson--Futaki invariant \eqref{Eq:DF_invariant_expansion} we see that the quantity
\[
\langle \theta(\widetilde{y}_\varepsilon), \xi_\varepsilon \rangle = \int_M \theta(y_{\varepsilon,\infty})f_\varepsilon \omega_\varepsilon^m \wedge \omega_{B,\varepsilon}^n
\]
is, up to a constant, equal to the opposite of the subleading-order term $W_1$, which is negative since the fibration $Y_y \to B$ is polystable.
More precisely, we have shown that if $Y_y \to B$ is polystable in the sense of fibrations, then
\[
\langle \theta(\widetilde{y}_\varepsilon), \xi_\varepsilon \rangle \le 0
\]
with equality holding if and only if $Y_{\tilde y_\varepsilon} \to B$ is isomorphic to $Y_y \to B$.
Therefore, the inequality \eqref{eq:theta_inner_product_positive} forces $\langle \theta(\widetilde{y}_\varepsilon), \xi_\varepsilon \rangle = 0$, and from Proposition \ref{Prop:zero_in_orbit} we obtain that $\theta(\widetilde{y}_\varepsilon)=0$.

If $y$ has a non-discrete stabiliser, we project orthogonally to a maximal torus in the stabiliser, and we obtain an associated Lie algebra $\mf{k}_{T^\perp}$ and the corresponding group $K_{T^\perp}$.
Arguing as before, we obtain $\widetilde{y}_\varepsilon \in K_{T^\perp}\cdot w$ such that $\theta_{T^\perp}(\widetilde{y}_\varepsilon)=0$.
From \cite[Theorem 5.25]{szekelyhidi14book}, it follows that there exists $y_{1} \in K_{T^\perp}^{\bb{C}}\cdot \widetilde y$ such that $y_{1}$ is a critical point for $\norm{\theta_\varepsilon}^2$. This implies \cite[Lemma 5.23]{szekelyhidi14book} that $\theta_\varepsilon(y_{1}) \in \left( \liecpt \right)_{y_{1}}$.
Since $\widetilde{y}_\varepsilon$ is in the same orbit as $y$, so is $y_1$, so the function $\theta (y_{\varepsilon,1})$ also belongs to the Lie algebra $ \left(\liecpt\right)_{y}$ of the stabiliser of $y$. Therefore, stability implies that
\[
\langle \theta_\varepsilon(y_{1}), \theta_\varepsilon(y_1) \rangle = 0,
\]
so $\theta_\varepsilon(y_1)=0$. Since $V_\pi^+$ is closed under the action of the group, the point $y_1$ is in fact in $V_\pi^+$.
\end{proof}

Our main result \ref{thm:main} then is a consequence of Theorem \ref{Thm:stability}.

\begin{corollary}
Let $(X, H_X) \to (B, L)$ be a fibration admitting an optimal symplectic connection. If $(Y, H_Y) \to B$ is a deformation of $X \to B$ that is fibration stable with respect to $L_\varepsilon$, for a small $\varepsilon >0$, then $(Y, H_Y) \to (B, L_\varepsilon)$ admits an optimal symplectic connection.
\end{corollary}

\bibliography{osc.bib}
\bibliographystyle{amsplain}

\end{document}